\RequirePackage{rotating}
\documentclass[12pt]{article}

\usepackage[margin=1in]{geometry}

\usepackage{amsmath}
\usepackage{amssymb}
\usepackage{amsthm,amscd}
\usepackage{url}
\usepackage{graphicx}

\usepackage{enumitem}

\usepackage[normalem]{ulem}

\usepackage{tikz} 
\usetikzlibrary{automata,arrows,shapes,topaths,trees,backgrounds,decorations.pathreplacing,positioning}

\usepackage{hyperref}

\usepackage[all,cmtip]{xy}
\usepackage{varwidth}
\usepackage{xspace}

\newtheorem{theorem}{Theorem}[section]
\newtheorem{lemma}[theorem]{Lemma}

\newtheorem{corollary}[theorem]{Corollary}

\newtheorem{proposition}[theorem]{Proposition}
\newcounter{claims}[theorem]

\theoremstyle{definition}
\newtheorem{definition}[theorem]{Definition}

\newtheorem{question}[theorem]{Question}

\numberwithin{subcase}{cases}

\theoremstyle{remark}

\newtheorem{claim}[claims]{Claim}

\newcommand{\mc}[1]{\mathcal{#1}}

\newcommand{\B}{\mathsf{B}}

\newcommand{\BA}{\textup{\textbf{BA}}\xspace}
\newcommand{\UBA}{\textup{\textbf{UBA}}\xspace}

\DeclareMathOperator{\ran}{ran}

\DeclareMathOperator{\dom}{dom}

\newcommand{\nequiv}{\not\equiv}

\begin{document}

\title{Boolean algebras are faithfully Borel complete}
\author{David Gonzalez, Matthew Harrison-Trainor\footnote{Harrison-Trainor was supported by a Sloan Research Fellowship and NSF grant No. DMS-2452105. Harrison-Trainor received access to ChatGPT Pro through OpenAI’s academic researcher support program.}, and Antonio Montalb\'an,\footnote{Antonio Montalb\'an was supported by NSF grant No. DMS-2554076.}}% and Pierre Simon}

\makeatletter
\def\blfootnote{\xdef\@thefnmark{}\@footnotetext}
\makeatother

\maketitle

\begin{abstract}
We show that Boolean algebras are faithfully Borel complete. As a consequence: (a) infinitary Vaught's conjecture is false for Boolean algebras; (b) Boolean algebras have unbounded Scott spectral gaps, and (c) there is a Borel class of Boolean algebras on which isomorphism fails the Glimm-Effros dichotomy.
\end{abstract}

\noindent \textit{This manuscript was written by the authors and was used to generate a Lean-verified proof available at https://github.com/MatthewHT/Boolean-algebras-are-faithfully-Borel-complete. The manuscript is still a draft, some of the proofs should be expanded with more details, and there are likely some local errors which we plan to revise in the coming weeks. We are posting the draft, which is not quite in the normal state of preparation in which we would like to present it, because Serafim Batzoglou has notified us that he has independently posted a Lean proof that Boolean algebras have unbounded Scott spectral gaps, which is a consequence of the fact that Boolean algebras are faithfully Borel complete and a result which we also obtained along the way. Searafim Batzoglou's Lean code is available at https://github.com/SerafimBatzoglou/boolean-scott-spectral-gaps.}

\section{Introduction}

While the continuum hypothesis is independent from ZFC, it is true for all Borel sets, it is true for sufficiently nice (e.g., analytic) sets. Silver \cite{silver1980} showed that for any co-analytic equivalence relation has either at most countably-many classes or continuum-many classes (in fact, a perfect set). On the other hand, there are analytic equivalence relations which have $\aleph_1$ classes.

Given a theory $T$ of first-order logic, the equivalence relation of isomorphism is an analytic equivalence relation on the space of countable models. Vaught conjectured that nevertheless there are countably-many or continuum-many countable models up to isomorphism. Morley \cite{morley1970} showed that there are either countably-many, $\aleph_1$-many, or continuum-many. Vaught's conjecture has been proved for $\omega$-stable theories \cite{hms1984} and superstable theories of finite rank \cite{buechler2008}. Vaught's conjecture for first-order theories is also easily verified for Boolean algebras \cite{iverson1991,camerlo-gao2001}.

Many of the methods used to study Vaught's conjecture come from infinitary logic. Thus it is natural to extend Vaught's conjecture to the infinitary logic $\mc{L}_{\omega_1 \omega}$. Infinitary Vaught's conjecture states that every sentence $\varphi$ of infinitary logic has either countably-many or continuum-many countable models. Steel \cite{steel1978} proved infinitary Vaught's conjecture for linear orders and trees. In this paper, we consider the question of infinitary Vaught's conjecture for Boolean algebras. This is a natural case to consider as in many ways Boolean algebras behave similarly to linear orders, and so one might hope to extend Steel's arguments to Boolean algebras. However, we show that this is not true: infinitary Vaught's conjecture is false for Boolean algebras.

The strategy that was followed will be described in more detail in the subsequence sections. To summarize, rather than attack Vaught's conjecture for Boolean algebras directly, we could instead consider the question of whether Boolean algebras are faithfully Borel complete. If not, then hopefully we would learn some new ideas to prove Vaught's conjecture. On the other hand, if we show that Boolean algebras are faithfully Borel complete, then this implies that infinitary Vaught's conjecture for Boolean algebras is true if and only if the full infinitary Vaught's conjecture is true.

\begin{theorem}
    Boolean algebras are faithfully Borel complete.
\end{theorem}

\noindent As it turns out, not long before this work was completed, Ackerman, Freer, and Knight \cite{afk2026} announced a counterexample to Vaught's conjecture.

\begin{corollary}
    Infinitary Vaught's conjecture is false for Boolean algebras.
\end{corollary}

\noindent The remainder of the introduction provides some history of the problem, including several results which, while not directly used in this paper, describe the history of the author's thoughts about this problem and motivate the form that the final argument takes. We plan to write up these notes in a later companion article. We also highlight, for the reader interested purely in Boolean algebras, Theorem \ref{thm:rigid-ketonen} which is a strengthening of Ketonen's theorem.

\subsection{Vaught's conjecture for linear orders and trees}

Rubin \cite{rubin1974} and Steel \cite{steel1978} verified that Vaught's conjecture is true for linear orders and trees.

\begin{theorem}[Steel \cite{steel1978}]
    Vaught's conjecture is true for linear orders and, more generally, trees.
\end{theorem}

By a tree, Steel means a partial order such that the set of predecessors of any element is linearly ordered. We will reserve the term \textit{simple tree} for a rooted, acyclic graph, i.e., a tree in which each element has a unique parent.

More recently, Gonzalez and Montalb\'an introduced the a strengthening of Vaught's conjecture, called the $\omega$-Vaught's conjecture, and proved that it is true for linear orders.

\begin{theorem}[Gonzalez and Montalb\'an \cite{gonzalez-montalban2023}]
    $\omega$-Vaught's conjecture is true for linear orders. If $\alpha<\omega_1$ and $\varphi$ is a $\Pi_\alpha$ sentence in the
order language implying the axioms of linear orders, then either:
    \begin{enumerate}
        \item $\varphi$ has at most countably many countable models up to isomorphism,
all of parameterized Scott rank below $\alpha+\omega$, or
\item $\varphi$ has
uncountably many countable models with pairwise distinct
$\Pi_{\alpha+\omega}$ theories.
    \end{enumerate}
\end{theorem}

The key idea in both of these arguments is to deconstruct the linear order into subintervals, and understand how the Scott ranks of these subintervals interact, e.g., how the Scott rank of $A$ and $B$ relates to the Scott rank of $A + B$ and $A+1+B$, and how the Scott ranks of $A_i$ relate to the Scott rank of $\sum_{i < \omega} A_i$. For example, Gonzalez and Montalb\'an \cite[Corollary~19]{gonzalez-montalban2023} show that the Scott rank of $\sum_{i < \omega} A_i$ is ... Given $\mc{A} \models \varphi$, a subinterval of $\mc{A}$ of high enough Scott rank can be swapped out for a non-isomorphic interval to obtain $\mc{B} \models \varphi$. If one does this carefully, one can construct many non-isomorphic models.

% Current work on simple trees.

\subsection{Rank one sum and Ketonen's theorem}

In Boolean algebras, the corresponding construction to the sum of linear orders is a 1-point sum of Boolean algebras. Given algebras $B_i$, it is perhaps easiest to think of the 1-point sum in terms of the Stone duals $X_i$. The 1-point sum of the $B_i$ is the Boolean algebra of the 1-point compactification of the $X_i$. In terms of Boolean algebras, the 1-point sum is the subalgebra of the product $\prod_{i < \omega} B_i$ consisting of all sequences that are eventually $0$ or $1$. We write $\sum^*_{i < \omega} B_i$ for the 1-point sum.

Recall that for linear orders, we can bound the Scott rank of the sum of linear orders in terms of the Scott ranks of the orders invovled. Montalb\'an and Simon showed that this is not true for 1-point sums of Boolean algebras.

\begin{theorem}[Montalb\'an and Simon \cite{montalban-simon2017,gonzalez-montalban2023}]\label{thm:one-point-sum-rank}
    For each $\alpha < \omega_1$ there are Boolean algebras $(B_n)_{n \in \omega}$ of Scott rank $< \omega + \omega$ such that $\sum B_n$ has Scott rank $\alpha$.
\end{theorem}

%The algebras involved are ... which must satisfy the relations ... Then the 1-point sum is $\sum^* ...$. It is not obvious that one can find such algebras. 

The algebras involved are obtained from the following powerful theorem of Ketonen.

\begin{theorem}[Ketonen \cite{ketonen1978}]
    Every countable commutative semigroup embeds into the semigroup of Boolean algebras under direct product.
\end{theorem}

Ketonen proved this theorem in part to resolve a problem of Tarski by showing that there is a Boolean algebra $B$ such that $B^2 \ncong B$ but $B^3 \cong B$. Ketonen remarks that these algebras are, in his terminology, depth 4. One can also check that they all have Scott rank $< \omega^2$. One of the main ingredients in this paper is a strengthening of this theorem, given in Theorem \ref{thm:rigid-ketonen}.

Montalb\'an and Simon also showed that the general situation of 1-point sums is unavoidable when studying Vaught's conjecture for Boolean algebras.

\begin{theorem}[Montalb\'an and Simon \cite{montalban-simon2017,gonzalez-montalban2023}]\label{thm:one-point-sum-vaught}
    If there is an $\mc{L}_{\omega_1 \omega}$ counterexample to Vaught's conjecture for Boolean algebras, then there another one, $T$, of the following form: For some $\alpha < \omega_1$, all the models of $T$ are
1-point sums of Boolean algebras of rank $\leq \alpha$, and $T$ is complete at level $\alpha + \omega$.
\end{theorem}

Thus, if we are showing that Boolean algebras are faithfully Borel complete, it makes sense to restrict out attention to 1-point sums. Neither Theorem \ref{thm:one-point-sum-rank} or \ref{thm:one-point-sum-vaught} are used directly as ingredients in this paper, but they are vital guideposts along the way.

\subsection{Borel reducibility}

In their seminal paper \cite{friedman-stanley1989}, Friedman and Stanley introduced the Borel reducibility theory for classes of countable structures.

\begin{definition}[Friedman and Stanley \cite{friedman-stanley1989}]
    Let $\mathbb{K}$ and $\mathbb{L}$ be isomorphism-invariant Borel
    classes of structures with domain $\mathbb{N}$. A \emph{Borel
    reduction} from $\mathbb{K}$ to $\mathbb{L}$ is a Borel map
    $\Phi:\mathbb{K}\to\mathbb{L}$ such that, for all
    $\mathcal{A},\mathcal{B}\in\mathbb{K}$,
    \[
        \mathcal{A}\cong\mathcal{B}
        \quad\Longleftrightarrow\quad
        \Phi(\mathcal{A})\cong\Phi(\mathcal{B}).
    \]
    If such a map exists, $\mathbb{K}$ is \emph{Borel reducible} to
    $\mathbb{L}$. The class $\mathbb{L}$ is \emph{Borel complete} if
    every such $\mathbb{K}$ is Borel reducible to $\mathbb{L}$.
\end{definition}

If a class of structures is Borel complete, this means that isomorphism in that class of structures is as complicated as isomorphism on any class of structures. Friedman and Stanley showed that graphs, linear orders, trees, and many other classes of structures are Borel complete. For a class to be Borel complete, it suffices to show that there is a Borel reduction from the class of graphs to that class. Recently, Paolini and Shelah \cite{ps-borel} and Laskowski and Ulrich \cite{lu-borel} have published arguments showing that torsion-free abelian groups are Borel complete. It has been known for some time that Boolean algebras are Borel complete.

\begin{theorem}[Camerlo and Gao \cite{camerlo-gao2001}]
    Boolean algebras are Borel complete.
\end{theorem}

Friedman and Stanley also introduced a strengthening which is now called being faithfully Borel complete. Many Borel complete classes, such as torsion-free abelian groups \cite{ps-faithful}, fields \cite{graphs-fields}, and graphs \cite{friedman-stanley1989} are faithfully Borel complete. Usually this is because the usual Borel reduction is a Borel equivalence of categories \cite[e.g., Theorems~1.1--1.2]{graphs-fields}, but a faithful Borel reduction might, in general, be weaker.

\begin{definition}[Friedman and Stanley \cite{friedman-stanley1989}]
    A Borel reduction $\Phi:\mathbb{K}\to\mathbb{L}$ is \emph{faithful}
    if the isomorphism saturation of its range,
    \[
        \bigl\{\mathcal{B}\in\mathbb{L} :
        \mathcal{B}\cong\Phi(\mathcal{A})
        \text{ for some }\mathcal{A}\in\mathbb{K}\bigr\},
    \]
    is Borel, or equivalently, if for all Borel sets $A \subseteq \mathbb{K}$ the saturation of the image of $A$,
    \[ \bigl\{\mathcal{B}\in\mathbb{L} :
        \mathcal{B}\cong\Phi(\mathcal{A})
        \text{ for some }\mathcal{A}\in A \bigr\}, \]
    is Borel. The class $\mathbb{L}$ is \emph{faithfully Borel complete}
    if every isomorphism-invariant Borel class of countable structures
    admits a faithful Borel reduction to $\mathbb{L}$.
\end{definition}

The arguments that some class is Borel complete usually fall into one of two forms. The first is to find an encoding of graphs in that class, e.g., in the argument that fields are Borel complete in \cite{graphs-fields}, the vertices of the graph are encoded as solutions to one equation, and given two vertices $a$ and $b$, whether there is an edge between $a$ and $b$ is encoded by whether the field includes a solution to another equation with parameters $a$ and $b$. This the graph is interpretable within the structure. This results in a faithful Borel reduction. The way to show that a class is Borel complete is, given a graph, to form the tree of tuples of that graph (see \cite{friedman-stanley1989,htm-tuples}) and then encode the tree of tuples. This is how the Borel completeness of linear orders and simple trees is proved, and does not result in a faithful Borel reduction. Essentially, this is because being the tree of tuples of some structure is not a Borel property \cite{gk-tuples}.

Gao showed that linear orders and simple trees are not faithfully Borel complete by showing that isomorphism satisfies a Glimm-Effros dichotomy---a strengthening of Vaught's conjecture---which is not true for structures in general.

\begin{theorem}[Gao \cite{gao2001}]
    Linear orders and simple trees are not faithfully Borel complete.
\end{theorem}

Friedman and Stanley were explicitly thinking about Vaught's conjecture when they introduced faithful Borel completeness. They point out that, since Vaught's conjecture is true for linear orders and trees, one path to proving Vaught's conjecture would be to show that they are faithfully Borel complete. Of course, as we now know, this is not the case. Now that we know that infinitary Vaught's conjecture is false, the situation reverses: To show that infinitary Vaught's conjecture fails for a class of structures, it suffices to show that that class is faithfully Borel complete.

\begin{question}[Paolini, recorded in \cite{gh-gaps}]
    Are Boolean algebras faithfully Borel complete?
\end{question}

\subsection{Scott spectral gaps}

Montalb\'an had asked whether a $\Pi_2$ theory must have a model of Scott rank at most $2$. Surprisingly, Harrison-Trainor \cite{ht-spectra} showed that this is not the case.

\begin{theorem}[Harrison-Trainor \cite{ht-spectra}]
    For every $\alpha<\omega_1$ there is a satisfiable $\Pi_2$ sentence
    $T$ such that every countable $\mathcal{A}\models T$ satisfies
    $\operatorname{SR}(\mathcal{A})\geq\alpha$.
\end{theorem}

We say that an $\mc{L}_{\omega_1,\omega}$ sentence $T$ (which we think of as defining a Borel class of structures) has \emph{bounded Scott spectral gaps} if there is a function $D:\omega_1\to\omega_1$ such that, for every $\alpha<\omega_1$, every satisfiable $\Pi_\alpha$ extension $T'$ of $T$ has a countable model $\mathcal{A}$ with $\operatorname{SR}(\mathcal{A})\leq D(\alpha)$. Otherwise, $T$ has \emph{unbounded Scott spectral gaps}. What is the behaviour of natural classes of structures? Gonzalez and Harrison-Trainor showed that linear orders have bounded Scott spectral gaps.

\begin{theorem}[Gonzalez and Harrison-Trainor \cite{gh-gaps}]
    Every satisfiable $\Pi_\alpha$ sentence $T$ of linear orders has a
    countable linear order $\mathcal{B}\models T$ with a $\Pi_{\alpha+4}$
    Scott sentence. In particular,
    $\operatorname{SR}(\mathcal{B})\leq\alpha+3$.
\end{theorem}

Soon after, Harrison-Trainor and Kim \cite{hk-trees} showed that simple trees have bounded Scott spectral gaps.

\begin{theorem}[Harrison-Trainor and Kim \cite{hk-trees}]
    Every satisfiable $\Pi_\alpha$ sentence $\varphi$ of simple trees,
    in the language of the root and parent relation, has a countable
    tree $\mathcal{A}\models\varphi$ with a $\Pi_{\alpha+3}$ Scott
    sentence. In particular, $\operatorname{SR}(\mathcal{A})\leq\alpha+2$.
\end{theorem}

Having unbounded Scott spectral gaps is preserved upwards under faithful Borel reducibility.

\begin{theorem}[Gonzalez and Harrison-Trainor \cite{gh-gaps}]
    Let $S$ and $T$ be $L_{\omega_1,\omega}$ sentences, possibly in
    different languages. If there is a faithful Borel embedding
    $\Phi:\operatorname{Mod}(T)\to\operatorname{Mod}(S)$, then
    unbounded Scott spectral gaps for $T$ imply unbounded Scott
    spectral gaps for $S$. In particular, every faithfully Borel
    complete class has unbounded Scott spectral gaps.
\end{theorem}

Thus any class of structures which is faithfully Borel complete has unbounded Scott spectral gaps, and so linear orders and trees are not faithfully Borel complete. This had already been shown by Gao \cite{gao2001}, but Gao's argument required proving a strengthening of Vaught's conjecture for linear orders and trees, whereas the question of the boundedness of Scott spectral gaps is potentially independent.

It is natural to ask whether Boolean algebras have bounded Scott spectral gaps. There are two mains facts about linear orders which are used in the argument that they have bounded Scott spectral gaps. The first is that the back-and-forth types of tuples in a linear order are determined by the back-and-forth types of the intervals they break the order up into. Something similar is true for Boolean algebras. The second is a theorem of Lindenbaum and Tarski \cite[Theorem~1.44]{tarski1956} that for linear orders $K$ and $L$ if, for each $n$, $n K$ is an initial segment of $L$ then $K + L \cong L$. It follows from Ketonen's theorem \cite{ketonen1978} that the corresponding fact is not true for Boolean algebras. Thus it is natural to ask whether Boolean algebras have bounded Scott spectral gaps. If they do, then Boolean algebras are not faithfully Borel complete. Gonzalez and Harrison-Trainor showed that they have unbounded Scott spectral gaps.

\begin{theorem}
    Boolean algebras have unbounded Scott spectral gaps. In particular, for each $\alpha$, there is a $\Pi_{\omega + \omega}$ sentence $\varphi$ such that all the models of $\varphi$ have Scott rank $\geq \alpha$.
\end{theorem}

In fact, the example of Montalb\'an and Simon in Theorem \ref{thm:one-point-sum-rank} is almost such an example, except that given the Boolean algebra $B$ constructed for $\alpha$, instead of showing that there is one non-isomorphic algebra $C \equiv_\alpha B$, we must show that every algebra $C \equiv_\alpha B$ has Scott rank $\alpha$. This requires knowing more about the algebras out of which $B$ was constructed, and in particular about how they embed into each other as subalgebras. Examining the proof of Ketonen's theorem, all choices are made generically or freely, and so one would expect that of the resulting algebras, $B_b$ is only a subalgebra of $B_a$ if $a = b + c$ for some other $c$, and $B_a = B_b + B_c$. This is in fact the case, though Ketonen's proof is quite long and one must follow the correct threads all the way through the proof. This turns out to be one of the key ingredients in the argument that Boolean algebras are faithfully Borel complete. We do not produce the proof of the unboundedness of Scott spectral gaps for Boolean algebras here as it follows from the faithful Borel completeness. We plan to write an independent exposition of this example as the ideas involved were an important part of of the process towards the results of this paper.

The formal statement of this strenthening of Ketonen's theorem is as follows. A monoid $M$ is conical if whenever $a + b = 0$, $a = b = 0$. This is equivalent to the condition that $M^* = M - \{0\}$ is a subsemigroup of $M$.

\begin{theorem}\label{thm:rigid-ketonen}
    Let $M$ be a countable commutative conical monoid. Then there are Boolean algebras $B_m$, for $m \in M$, such that
    \begin{enumerate}
        \item $B_0$ is trivial and $B_a \oplus B_b \cong B_{a+b}$.
        \item If $B_a \cong B_b$, then $a = b$.
        \item If $B_b \cong B_a \oplus D$ for some algebra $D$, then there is a $t \in M$ such that $a + t = b$ and $D \oplus B_s \cong B_{s+t}$ for every non-zero $s \in M$. If $t \neq 0$, then $B_t \cong D \oplus E$ for some $E$ and $B_s \oplus E \cong B_s$ for all non-zero $s \in M$.
    \end{enumerate}
\end{theorem}

\section{A rigid Ketonen construction}

We prove Theorem \ref{thm:rigid-ketonen}. Rather than reproduce Ketonen's entire proof, we explain how to modify it. At every point, we only add addition hypotheses and get additional conclusions from them. We will underline such additions. The exposition in Pierce's article \cite{pierce1989} is a little cleaner, and so we reference the numbering from that article in parentheses following each statement. We will generally argue only for the additional conclusions rather than rehashing the original argument.

% \begin{theorem}\label{thm:rigid-ketonen}
%     Let $M$ be a countable commutative conical monoid. Then there are countable Boolean algebras $B_m$, for $m \in M$, such that
%     \begin{enumerate}
%         \item $B_0$ is trivial and $B_a \oplus B_b \cong B_{a+b}$.
%         \item If $B_a \cong B_b$, then $a = b$.
%         \item If $B_b \cong B_a \oplus D$ for some algebra $D$, then there is a $t \in M$ and a Boolean algebra $E$ such that $a + t = b$, $B_t \cong D \oplus E$, and $B_s \oplus E \cong \B_s$ for all non-zero $s \in M$. In particular, $D \oplus B_s \cong B_{s+t}$ for every non-zero $s \in M$.
%     \end{enumerate}
% \end{theorem}

\subsection{Cantor-Bendixson analysis and associated invariants}

By Stone duality, we can associate countable Boolean algebras with Stone spaces. Since we are interested in countable Boolean algebras, the corresponding objects are metrizable Stone spaces. Let $\mc{C}$ be Cantor space and let $\mc{F}$ be the countable free Boolean algebra which is the Stone dual of $\mc{C}$; we can identify elements of $\mc{F}$ with clopen sets in $\mc{C}$.

It is easier to think of the Cantor-Bendixson analysis as taking place on the Stone space, though everything can be transferred to the Boolean algebra. Let $X$ be a metrizable Stone space. Recall that we define the Cantor-Bendixson derivatives of $X$ by
\[ \text{$X^{(0)} = X$,\;\; $X^{(\xi + 1)} = (X^{(\xi)})'$, \; and for $\eta$ a limit ordinal \; $X^{(\eta)} = \bigcap_{\xi < \eta} X^{(\xi)}$.}\]
There is some least $\nu = \nu(X)$ such that $X^{(\nu)} = X^{(\nu + 1)}$. This is the first invariant of $X$. Let $K(X) = X^{(\nu)}$ be the perfect kernel of $X$. Either $K(X)$ is empty (in which case we say that $X$ is scattered) or homeomorphic to Cantor space. The scattered Stone spaces correspond to the superatomic Boolean algebras.

A second invariant $\lambda = \lambda(X)$ is the least $\lambda$ such that $X^{(\lambda)} - K(X)$ is compact. The way to think of this is that an element of $X$ not in the perfect kernel can be assigned a Cantor-Bendixson rank measuring when it disappears in the Cantor-Bendixson process. It might be that there are elements of high Cantor-Bendixson rank, but they do not form any sequences converging to the perfect kernel. The invariant $\lambda(X)$ measures the Cantor-Bendixson rank of scattered points that do limit to the perfect kernel. We have $0 \leq \lambda(X) \leq \nu(X) < \omega_1$.

If $\lambda(X) < \nu(X)$, then $\nu(X)$ is a successor ordinal $\nu(X) = \mu + 1$, and $X^{(\mu)} - K(X)$ is finite. If $\lambda(X) < \nu(X)$, let $n(X) = |X^{(\mu)} - K(X)|$. If $\lambda(X) = \nu(X)$, let $n = -\infty$. For example, if non-empty $X$ is scattered, then it is homeomorphic to a successor ordinal with the order topology. If $X$ is homeomorphic to $\omega + \omega + 1$, then $n = 2$, $\lambda = 0$, and $\nu = 2$. These invariants behave as follows under sums.

\begin{proposition}[Proposition 1.6.1]
    If $X = Y \sqcup Z$ is a disjoint union of metrizable Boolean spaces, then
    \begin{enumerate}
        \item $\nu(X) = \max(\nu(Y),\nu(Z))$,
        \item $\lambda(X) = \max(\lambda(Y),\lambda(Z))$,
        \item $K(X) = K(Y) \sqcup K(Z)$,
        \item if $\nu(Y) < \nu(Z)$, then $n(X) = n(Z)$,
        \item if $\nu(Y) = \nu(Z)$, then $n(X) = n(Y) + n(Z)$.
    \end{enumerate}
\end{proposition}

For each $p \in K(X)$, we can measure the Cantor-Bendixson rank of the scattered elements limiting to $p$. This yields a rank function $r_X : K(X) \to \omega_1$ for $X$, defined by
\[ r_X(p) = \min (\xi : p \notin (X^{(\xi)} - K(X))^{-}).\]
If $K(X) = \varnothing$, then $r_X$ is the empty map.

\begin{proposition}[Proposition 1.9.2]
    If $Y$ is a clopen subset of $X$, then $r_Y = r_X \upharpoonright K(Y)$.
\end{proposition}

Together with the invariants already defined, this gives a complete characterization of Stone spaces up to homeomorphisms of the perfect kernel.

\begin{theorem}[Theorem 1.10.1]\label{thm:stone-space-classification}
    If $X$ and $Y$ are metrizable Boolean spaces, then $X$ is homeomorphic to $Y$ if and only if $\nu(X) = \nu(Y)$, $\lambda(X) = \lambda(Y)$, $n(X) = n(Y)$, and there is a homeomorphism $\phi$ of $K(X)$ to $K(Y)$ such that $r_X = r_Y \circ \phi$.
\end{theorem}

The rank function is upper semicontinuous and $\lambda(X) = \sup \{ r_X(p) : p \in K(X)\}$. Any such rank function can be realized. We say that a non-empty Stone space $X$ is uniform if $\nu(X) = \lambda(X)$.

\begin{theorem}[Theorem 1.11.1]
    If $r : \mc{C} \to \omega_1$ is an upper semicontinuous mapping then there is a uniform metrizable Stone space $X$ such that $K(X) = \mc{C}$ and $r_X = r$ (whence $\nu(X) = \lambda(X) = \sup_{p \in \mc{C}} r(p)$).    
\end{theorem}

The following remark follows from the uniqueness theorem above.

\begin{corollary}[Corollary 2.1.4]\label{cor:2.1.4}
    If $X$ is uniform and $Y$ is scattered with $\nu(Y) \leq \nu(X) = \lambda(X)$, then $X \sqcup Y \cong X$.
\end{corollary}

All of these invariants can be transferred to Boolean algebras via Stone duality. We write, e.g., $\lambda(B)$, $\nu(B)$, etc., and say that a Boolean algebra is uniform if its corresponding Stone space is. Let \BA be the monoid of isomorphism types of countable Boolean algebras under product, and let \UBA be the subsemigroup of isomorphism types of countable uniform Boolean algebras.

\subsection{m-monoids}

An m-monoid (short for measure monoid) is a commutative monoid $M$ whose zero element is the unique invertible element. Equivalently, $M$ has a commutative and associative binary operation $+$ and an identity element $0$ such that if $a + b = 0$ then $a = b = 0$. A commutative monoid $M$ is an m-monoid if and only if $M^* = M - \{0\}$ is a subsemigroup of $M$. Any commutative semigroup can be embedded in an m-monoid by adjoining a new additive identity $0$.  By an m-monoid homomorphism we mean a homomorphism of monoids $\Phi : M \to N$ such that $\Phi(a) = 0_N$ if and only if $a = 0_M$. 

Several particular monoids will be important. We will introduce fewer monoids than Pierce and Ketonen do to simplify the argument.

\begin{definition}
    $\mc{N}^{0^*}$ is the commutative semigroup of maps $\theta: \omega+1 \to \omega+1$ satisfying one of the following conditions, where $\equiv$ is the equivalence relation of equality almost everywhere. Let $0^*$ be the constant function which is $0$ on each input, and let $\omega^*$ be the constant function which is $\omega$ on each input.
    \begin{enumerate}
        \item $\theta \equiv 0^*$; % TODO: $\theta(\omega) = 0$?
        \item $\theta \equiv \omega^*$ and $\theta(\omega) = \omega$; or
        \item $\theta(k) < \omega$ for almost all $k$ and $\lim_{k \to \omega} \theta(k) = \omega = \theta(\omega)$.
    \end{enumerate}
    Addition is defined componentwise: $(\theta+\chi)(k) = \theta(k) + \chi(k)$ with $\omega + k = k + \omega = \omega$ for any $k \leq \omega$. Adjoin an additional element $0$ (distinct from $0^*$) as the additive identity to expand $\mc{N}^{0^*}$ to an m-monoid $\mc{N}^0$. Set $0 \equiv 0^*$.
\end{definition}

\begin{definition}
    $\mc{P}$ is the m-monoid obtained from $\mc{N}^0$ by modding out by $\equiv$. Let $[\theta] = \{ \chi \in \mc{N}^0 : \theta \equiv \chi \}$ be the equivalence class of $\theta$, and let $\mc{P} = \{ [\theta] : \theta \in \mc{N}^0 \}$. Define the addition operation on $\mc{P}$ compatibly, so that $[\theta] + [\chi] = [\theta + \chi]$.
\end{definition}

We have a quotient map $\Pi_0 : \mc{N}^0 \to \mc{P}$.

For any set $X$, let $X^{<\omega}$ denote the set of all finite tuples from $X$, including the empty tuple $()$. For an m-monoid $M$, the set of nonempty tuples from $M$ is $M^{<\omega} - \{()\}$. For $\mathbf{a} = (a_0,\ldots,a_{n-1})$ we denote by $|\mathbf{a}|$ the length $n$ of $\mathbf{a}$. We get a partial operation on $M^{<\omega} - \{()\}$ defined componentwise for sequences of the same length by
\[ (a_0,\ldots,a_{n-1}) + (b_0,\ldots,b_{n-1}) = (a_0 + b_0,\ldots,a_{n-1} + b_{n-1}).\]
There is a map $T : M^{<\omega} - \{()\} \to M$, called the trace map, defined by
\[ T((a_i)_{i < n}) = \sum_{i < n} a_i.\]
This map satisfies $T(\mathbf{a} + \mathbf{b}) = T(\mathbf{a}) + T(\mathbf{b})$. Also, $T(\mathbf{a}) = 0$ if and only if $\mathbf{a}$ is a sequence of zeros.

Given $\mathbf{a} = (a_i)_{i < n}$ and $\mathbf{b} = (b_j)_{j < m}$ in $M^{<\omega} - \{()\}$, we say that $\mathbf{a}$ is a refinement of $\mathbf{b}$, and write $\mathbf{a} \preceq \mathbf{b}$, if there is a map $\lambda : n \to m$ such that $b_j = \sum_{\lambda(i) = j} a_i$. This is reflexive and transitive. In particular, any permutation of the entries yields a refinement, and $(a_0,\ldots,a_{n-1})$ and $(a_{0},\ldots,a_{n-1},0)$ are refinements of each other (writing $0$ as the empty sum in one direction). If $\mathbf{a}$ is a refinement of $\mathbf{b}$, $T(\mathbf{a}) = T(\mathbf{b})$.

\begin{definition}\label{def:derived-monoid}
    Given an m-monoid $M$, we form the derived monoid $\Delta M$ which is the set of all countably infinite subsets $\alpha$ of $M^{<\omega} - \{()\}$ satisfying the following three conditions.
    \begin{enumerate}
        \item Collection property (CP): If $\mathbf{a} \in \alpha$ and $\mathbf{a} \preceq \mathbf{b}$ then $\mathbf{b} \in \alpha$.
        \item Refinement property (RP): If $(a_i)_{i < n}$ and $(b_i)_{i < m}$ are in $\alpha$, then there is $(c_{i,j})_{i<n,j<m}$ in $\alpha$ such that $a_i = \sum_{j < m} c_{i,j}$ for $i < n$ and $b_j = \sum_{i < n} c_{i,j}$ for $j < m$. % TODO: non-zero?
        \item Splitting property (SP): If $(a_i)_{i < n} \in \alpha$ and $a_0 \in M^*$, then there are $b,c \in M^*$ such that $a_0 = b + c$ and $(b,c,a_1,\ldots,a_{n-1}) \in \alpha$.
    \end{enumerate}
    Given $\alpha, \beta \in \Delta(M)$, define
    \[ \alpha + \beta = \{ \mathbf{a} + \mathbf{b} : \mathbf{a} \in \alpha, \mathbf{b} \in \beta, |\mathbf{a}| = |\mathbf{b}|\}.\]
    Let $O = \{ (0), (0,0), (0,0,0),\ldots\}$.
\end{definition}

The CP implies that $\alpha \in \Delta M$ is closed under permutations of its sequences. Thus the SP applies to every coordinate. Also, if $(a_0,\ldots,a_{n-1}) \in \alpha$ and $(b_0,\ldots,b_{m-1}) \in \beta$, then by the CP $(a_0,\ldots,a_{n-1},0,\ldots,0) \in \alpha$ and $(0,\ldots,0,b_0,\ldots,b_{m-1}) \in \beta$ so that
\[ (a_0,\ldots,a_{n-1},b_0,\ldots,b_{m-1}) \in \alpha + \beta.\]
We can extend the trace map to $\Delta M$, defining $T \alpha = T \mathbf{a}$ for any $\mathbf{a} \in \alpha$. The RP implies that this is well-defined as $T \mathbf{a} = T \mathbf{b}$ for any $\mathbf{a}$ and $\mathbf{b} \in \alpha$.

\begin{proposition}[1.13.2]\label{prop:1.13.2}
    If $M$ is an m-monoid, then $(\Delta M, + ,O)$ is an m-monoid and $T : \Delta M \to M$ is a morphism of m-monoids. 
\end{proposition}

In particular, $T a = 0$ if and only if $a = O$.

\begin{definition}
    Let $\mc{N}^1$ be the set of all $\alpha \in \Delta \mc{N}^0$ such that
    \begin{enumerate}
        \item if $(\chi_i)_{i < n} \in \alpha$, $(\theta_i)_{i < n} \equiv (\chi_i)_{i<n}$, and $\sum_{i < n} \theta_i = \sum_{i < n} \chi_i$ then $(\theta_i)_{i < n} \in \alpha$;
        \item if $(\theta,\chi_1,\ldots,\chi_{n-1}) \in \alpha$ and $\theta \nequiv 0$ then there are $\theta = \psi_0 + \psi_1 \in \mc{N}^0$ with $\psi_0,\psi_1 \nequiv 0$ and $(\psi_0,\psi_1,\chi_1,\ldots,\chi_{n-1}) \in \alpha$.
    \end{enumerate}
    Recall that the additive identity is $O=\{(0),(0,0),(0,0,0),\ldots\}$.
\end{definition}

\begin{definition}
    Let $\mc{P}^1$ be the derived monoid $\Delta \mc{P}$. Let $\mc{Q}^1 = \{ \alpha \in \mc{P}^1 : T\alpha = [\omega^*]\}$. $\mc{Q}^1$ is a subsemigroup of $\mc{P}^1$ (but not a submonoid, as it does not contain the identity element).
\end{definition}

We can extend the quotient map $\Pi_0$ to a map $\Pi_1 : \mc{N}^1 \to \mc{P}^1$ by defining
\[ \Pi_1 \alpha = \{ ([a_i])_{i < n} : (a_i)_{i < n} \in \alpha \} = \{ (\Pi_0(a_i))_{i < n} : (a_i)_{i < n} \in \alpha \}.\]

\begin{proposition}[Lemma 2.10.2 and Proposition 2.10.3]\label{prop:2.10.3}
    $\Pi_1$ is a monoid homomorphism $\mc{N}^1 \to \mc{P}^1$. It satisfies the following lifting condition: If $\alpha \in \mc{P}^1$ and $T \alpha = \Pi_0 b$ with $b \in \mc{N}^0$, then there is a unique $\beta \in \mc{N}^1$ such that $\Pi_1(\beta) = \alpha$ and $T\beta = b$.
\end{proposition}

\begin{corollary}[Corollary 2.10.4]
    There is a unique semigroup homomorphism $\Gamma_1 : \mc{Q}^1 \to \mc{N}^1$ such that $\Pi_1 \circ \Gamma_1$ is the identity mapping of $\mc{Q}^1$ and $T \Gamma_1 \alpha = \omega^*$.
\end{corollary}

If $M$ is an m-monoid and $A \in \Delta^2 M$, then $A$ satisfies the strict hierarchy property (relative to $M$) if whenever $(\alpha,\beta_1,\ldots,\beta_{m-1}) \in A$ and $(a_0,\ldots,a_{n-1}) \in \alpha$, there are $\alpha_i \in \Delta M$ such that $(\alpha_0,\ldots,\alpha_{n-1},\beta_1,\ldots,\beta_{m-1}) \in A$ and $\sum_{i < n} \alpha_i = \alpha$, $T \alpha_i = a_i$ for all $i < n$. We will usually omit the qualifiers ``strict'' and ``relative to $M$'' when referring to this property.

\begin{definition}
    Let $\mc{N}^2$ be the set of all $A \in \Delta \mc{N}^1$ that satisfy the hierarchy property and:
    \begin{enumerate}
        \item if $(\alpha_0,\ldots,\alpha_{n-1}) \in A$ and $\beta_i \in \mc{N}^1$ satisfy $\Pi_1(\beta_i) = \Pi_1 (\alpha_i)$ for $i < n$ and $\sum_{i < n} \beta_i = \sum_{i < n} \alpha_i$ then $(\beta_0,\ldots,\beta_{n-1}) \in A$;
        \item if $(\alpha,\beta_1,\ldots,\beta_{n-1}) \in A$ and $\Pi_1 \alpha \neq 0$ then there are $\alpha = \gamma_0 + \gamma_1$ in $\mc{N}^1$ where $\Pi_1 \gamma_0 \neq 0$ and $\Pi_1 \gamma_1 \neq 0$ and $(\gamma_0,\gamma_1,\beta_1,\ldots,\beta_{n-1}) \in A$.
    \end{enumerate}
\end{definition}

\begin{definition}
    Let $\mc{P}^2$ be the collection of $\alpha \in \Delta \mc{P}^1$ satisfying the hierarchy property.

    Let $\mc{Q}^2 = \{ A \in \mc{P}^2 : TA \in \mc{Q}^1 \} = \{ A \in \mc{P}^2 : TTA = [\omega^*] \}$. $\mc{Q}^2$ is a subsemigroup of $\mc{P}^2$ (but not a submonoid, as it does not contain the identity element).
\end{definition}

We can extend the map $\Pi_1$ to a map $\Pi_2 : \mc{N}^2 \to \mc{P}^2$ by defining
\[ \Pi_2 A = \{ (\Pi_1(\alpha_i))_{i < n} : (\alpha_i)_{i < n} \in A \}.\]

\begin{proposition}[Lemma 2.11.4 and Proposition 2.11.5]\label{prop:2.11.5}
    $\Pi_2$ is a monoid homomorphism $\mc{N}^2 \to \mc{P}^2$. It satisfies the following lifting condition: If $A \in \mc{P}^2$ and $TA = \Pi_1 \beta$ with $\beta \in \mc{N}^1$, then there is a unique $B \in \mc{N}^2$ such that $\Pi_2(B) = A$ and $TB = \beta$.
\end{proposition}

\begin{corollary}[Corollary 2.11.6]
    There is a unique semigroup homomorphism $\Gamma_2 : \mc{Q}^2 \to \mc{N}^2$ such that $\Pi_2 \circ \Gamma_2$ is the identity mapping of $\mc{Q}^2$ and $T \Gamma_2 = \Gamma_1 T$.
\end{corollary}

We have the following diagram which commutes.
\[
\begin{CD}
\mc{Q}^2 @>{\Gamma_2}>> \mc{N}^2 @>{\Pi_2}>> \mc{P}^2 \\
@V{T}VV                 @V{T}VV              @V{T}VV \\
\mc{Q}^1 @>{\Gamma_1}>> \mc{N}^1 @>{\Pi_1}>> \mc{P}^1 \\
@V{T}VV                 @V{T}VV              @V{T}VV \\
\{[\omega^*]\} @>{[\omega^*]\mapsto\omega^*}>>
                        \mc{N}^0   @>{\Pi_0}>> \mc{P}.
\end{CD}
\]

% \begin{lemma}
%    The image of the embedding $\Delta^2 (\Psi \circ \Omega) : \mc{N}^2 \to \Delta^2 \mc{W}$ is pure in $\Delta^2 \mc{W}$.
% \end{lemma}
% \begin{proof}
    
% \end{proof}

% \subsection{Building Boolean algebras from trees}

% Given a tree $T \subseteq 2^{< \omega}$ with no dead ends we can build a Boolean algebras $B_T$ whose Stone space is homeomorphic to $[T] \subseteq 2^\omega$. The elements of the Boolean algebras correspond to clopen sets of $[T]$, which can be represented by finite antichains of nodes of $T$. Join and meet are union and intersection of clopen sets respectively.

\subsection{Measures and constructing algebras}

\begin{definition}
    Let $M$ be an m-monoid. An $M$-measure on a Boolean algebra $A$ is a map $\sigma : A \to M$ such that
    \begin{enumerate}
        \item $\sigma(x \dotplus y) = \sigma(x) + \sigma(y)$, and
        \item $\sigma(x) = 0$ if and only if $x = 0$.
    \end{enumerate}
    Let $\mc{M}(M)$ be the set of $M$-measures on $\mc{F}$.
\end{definition}

An $\mc{N}^2$-measure $\sigma$ on $\mc{F}$ induces the upper semicontinuous rank function $r : \mc{C} \to \omega+1$ given by
\[ r(p) = \min_{p \in x \in \mc{F}} \sup \{1+\xi : \xi \leq \omega,\ (TT \sigma(x))(\xi)>0\}.\]
Note that the corresponding $\lambda = \sup_p r(p)$ is $\sup \{ \xi \leq \omega : (TT\sigma(1))(\xi) > 0\}$.

Given an m-monoid $M$, there is a map $\delta : M \to \Delta M$ given by $\delta(a) = \{ (b_i)_{i < n} \in M^{<\omega} - \{()\} : \sum_{i<n} b_i = a\}$. Though we will not use them directly, Lemma 2.2.3 and Proposition 2.2.4 of Pierce show that $\delta M = \{ \delta(a) : a \in M\}$ is a submonoid of $\Delta M$, and that $\delta$ is an isomorphism whose inverse is the trace $T$ satisfying $T \delta a = a$.

% \begin{lemma}
%     For each $a \in N$, if $(a,\boldsymbol{b}) \in \delta c$ and $(a_0,\ldots,a_{n-1}) \in \delta a$, $(a_0,\ldots,a_{n-1},\boldsymbol{b}) \in \delta c$.
% \end{lemma}
% \begin{proof}
    
% \end{proof}

\begin{proposition}\label{prop:new}
    Let $M$ be a locally countable submonoid of $\mc{N}^2$ such that
    \begin{enumerate}
        \item $M$ has the refinement property, and
        \item if $(a_i)_{i < n} \in \alpha \in M$, then there are $\alpha_i \in M$ such that $T \alpha_i = a_i$ for $i < n$, and $\sum_{i < n} \alpha_i = \alpha$.
    \end{enumerate}
    Then $M^*$ is isomorphic to a subsemigroup of \UBA. For $a \in M$, let $B_a$ be the associated algebra (with $B_0$ the trivial algebra). If $a,b \in M$ and $B_b \cong B_a \oplus D$ for some algebra $D$, then there is a $t \in M$ with $a + t = b$ and $D \cong B_t + S$ where $S$ is superatomic and $\nu(S) < \omega$. For all $a\ in M$, $\nu(B_a) \leq \omega$, and $\nu(B_a) = \omega$ if $a \in \Gamma_2 \mathcal{Q}^2$.
\end{proposition}
\begin{proof}
    Given $a \in M^*$ we will build an $M$-measure $\sigma_a$ on the free countable Boolean algebra $\mc{F}$ and let $B_a$ be the uniform Boolean algebra determined by the corresponding ranking function. We set $B_0$ to be the trivial Boolean algebra. For $a \neq 0$, begin with $F_0 = \{\bot, \top\}$ and set $\sigma_a(\bot) = 0$ and $\sigma_a(\top) = a$. We extend $\sigma_a$ along an increasing sequence of finite subalgebras $F_k$ whose union is $\mc{F}$.
    
    We must satisfy the following requirements:
    \begin{enumerate}
        \item If $\sigma_a(x) = b$, and $(c_i)_{i < n} \in \delta b$, with all $c_i \neq 0$, then there are $x = y_0 \dotplus y_1 \dotplus \cdots \dotplus y_{n-1}$ with $\sigma_a(y_i) = c_i$.
        \item If $x = y_0 \dotplus y_1 \dotplus \cdots \dotplus y_{n-1}$ then $(\sigma_a(y_0),\ldots,\sigma_a(y_{n-1})) \in \delta \sigma_a(x)$.
    \end{enumerate}
    Given $\sigma_a$ defined on $F_k$ satisfying (2), and an instance of (1), we will show how to extend $\sigma_a$ to a larger algebra $F_{k+1}$ satisfying that instance of (1) and still satisfying (2). We will also show how, given some $x \in \mc{F}$, to extend $\sigma_a$ defined on $F_k$ to be defined on $x$ as well.

    Suppose that we have $x \in F_k$, $\sigma_a(x) = b$, and $(c_i)_{i < n} \in \delta b$ with all $c_i \neq 0$. Let $F_k$ have $\ell$ atoms $y_0,\ldots,y_{\ell-1}$. Let $x = \sum_{i \in I} y_i$. Expand $F_k$ to a finite algebra $F_{k+1} \subseteq \mc{F}$ by splitting each atom $y_i$ with $i \in I$ into a sum of $n$ atoms $y_i = \sum_{j < n} z_{i,j}$ of atoms. We have $(\sigma_{a}(y_i) : i \in I) \in \delta b$ and $(c_i : i < n) \in \delta b$. By the RP there is a common refinement $\{d_{i,j} : i \in I,j < n\}$ such that $\sigma_a(y_i) = \sum_{j < n} d_{i,j}$ and $c_j = \sum_{i \in I} d_{i,j}$. Put $\sigma_a(z_{i,j}) = d_{i,j}$ and extend this to $F_{k+1}$. This is compatible with $\sigma_a$ on $F_k$ as it assigns the same values to the atoms of $F_k$. Put $y_j' = \sum_{i \in I} z_{i,j}$. We have $x = y'_0 \mathbin{\dotplus} \cdots \mathbin{\dotplus} y'_{n-1}$ and $\sigma_a(y_j') = \sum_{i \in I} d_{i,j} = c_j$.

    The fact that (2) is satisfied follows from the way that $\sigma_a$ was defined on the atoms and then extended. If $x = y_0 \dotplus \cdots \dotplus y_{n-1}$, then we can write each $y_j$ as a sum of atoms of $F_{k+1}$. Then $\sigma_a(y_j)$ is the sum of the $\sigma_a$ applied to these atoms, and $\sigma_a(x)$ is the sum of all of these. Thus $\sigma_a(x) = \sum_{i < n} \sigma_a(y_i)$, whence $(\sigma_a(y_i))_{i < n} \in \delta \sigma_a(x)$.

    Now suppose that we have $\sigma_a$ defined on $F_k$ and $x \notin F_k$. There is a finite Boolean algebra $F_{k+1}$ extending $F_k$ with $x \in F_{k+1}$. Let $(x_i)_{i < n}$ be the atoms of $F_k$, and for each $i$ let $(y_{i,j})_{j < \ell_i}$ be the atoms of $F_{k+1}$ with $x_i = \sum_{j < \ell_i} y_{i,j}$. For each $i$, by the splitting property in Definition~\ref{def:derived-monoid}, starting with $(T \sigma_a(x_i)) \in \sigma_a(x_i)$ we can find $(\alpha_{i,j})_{j < \ell_i} \in \sigma_a(x_i)$ with each $\alpha_{i,j}$ non-zero. By hypothesis (2) of Proposition~\ref{prop:new}, there are $A_{i,j} \in M$ such that $T A_{i,j} = \alpha_{i,j}$ and $\sum_{j < \ell_i} A_{i,j} = \sigma_a(x_i)$. Put $\sigma_a(y_{i,j}) = A_{i,j}$.

    Now we may construct $B_a$ by starting with $F_0$ and alternately extending to satisfy each instance of (1) and to ensure that $\bigcup F_k = \mc{F}$. This yields an $M$-measure on $\mc{F}$. Since $\sigma_a(\top)=a$, $r : \mc{C} \to \omega+1$ given by
\[ r_a(p) = \min_{p \in x \in \mc{F}} \sup \{1+\xi : \xi \leq \omega,\ (TT \sigma_a(x))(\xi)>0\}\]
    is an upper semicontinuous rank function of $\mc{C}$ and $\lambda_a = \sup_p r_a(p) = \sup \{ \xi \leq \omega : (TTa)(\xi) > 0\}$.
    Let $B_a$ be the uniform Boolean algebra obtained from $r_a$ with $\nu_a = \lambda_a$ and $n = -\infty$. $B_a$ is determined up to isomorphism by $\sigma_a$ modulo automorphisms of $\mc{F}$. We now argue for several facts about $a \mapsto B_a$ to complete the argument. 

    \begin{claim}
        Let $b \leq a$ and let $x \in B_a$ have label $b$. Then $B_a \upharpoonright x \cong B_b$.
    \end{claim}
    \begin{proof}
        We use a back-and-forth argument to argue that $B_a \upharpoonright x \cong B_b$. The general case is that we have finite subalgebras $C \subseteq B_a \upharpoonright x$ and $D \subseteq B_b$. Given some finite extension $C^*$ of $C$ we must find an extension $D^*$ of $D$ (and vice versa) which are isomorphic. Let $x_0,\ldots,x_{n-1}$ be the atoms of $C$ and $y_0,\ldots,y_{n-1}$ the atoms of $D$. Let $x_{i,j}^*$ be the atoms of $C^*$ and write $x_i = \sum_{j < k_i} x_{i,j}^*$. Let $a_i = \sigma(x_i)$ and $a_{i,j} = \sigma(x_{i,j}^*)$. We have $a_i = \sum_{j < k_i} a_{i,j}$. So $(a_{i,j})_{j < k_i} \in \delta a_i$. Thus, by (1), there are $y_{i,j}^*$ in $B_b$ with $y_i = \sum_{j < k_i} y_{i,j}^*$ and  $\sigma(y_{i,j}^*) = a_{i,j}$. Let $D^*$ be generated by these. The reverse direction is similar.
    \end{proof}

    \begin{claim}
        If $a \neq 0$, then $B_a \ncong \mathbf{0}$, where $\mathbf{0}$ is the one-element Boolean algebra.
    \end{claim}
    \begin{proof}
        $B_a$ has non-empty perfect kernel.
    \end{proof}

    \begin{claim}
        If $a \neq b$ then $B_a \ncong B_b$.
    \end{claim}
    \begin{proof}
        Since $a \neq b$, there are $(a_i) \in a$ with $(a_i) \notin b$. Thus, without loss of generality, for any $(b_i) \in b$, there is some $i$ such that $a_i \neq b_i$. For these, there are $(c_j) \in a_i$ with $(c_j) \notin b_i$. Thus, without loss of generality, for any $(d_j) \in b_i$, there is some $j$ such that $c_j \neq d_j$. Then, again without loss of generality, there is some $n < \omega$ such that $c_j(n) \neq d_j(n)$. Follow this with a back-and-forth argument to show that they are different. % TODO
    \end{proof}

    \begin{claim}
        $B_a \oplus B_b \cong B_{a + b}$.
    \end{claim}
    \begin{proof}
        Let $c = a + b$. Then $(a,b) \in \delta c$. So there are complementary elements $x,y$ with $B_c \upharpoonright x \cong B_a$ and $B_c \upharpoonright y \cong B_b$. Then $B_c \cong B_a \oplus B_b$.
    \end{proof}

    \begin{claim}
        For all $a \in M$, $\nu(B_a) \leq \omega$. If moreover $a \in \Gamma_2(\mc{Q}^2)$, then $\nu(B_a) = \lambda(B_a) = \omega$.
    \end{claim}
    \begin{proof}
        For $a=0$ the rank bound holds because $B_0$ is trivial. For $a\neq0$ we defined $B_a$ to be the uniform Boolean algebra obtained from $r_a$ with $\nu = \lambda$. This is always at most $\omega$. If $a \in \Gamma_2(\mc{Q}^2)$, then $TTa = \omega^*$, and so $\nu = \lambda = \omega$.
    \end{proof}
    
    \begin{claim}
        If $B_a \cong C + D$, then there are $b,c \in M$ such that $C \cong B_b \oplus C'$ and $D \cong B_c \oplus D'$ where $C'$ and $D'$ are superatomic with $\nu(C') < \omega$ and $\nu(D') < \omega$.
    \end{claim}
    \begin{proof}
        Let $B_a \cong C + D$. Write $X_a = Y \sqcup Z$ for the induced clopen partition of the Stone dual. We have $K(X_a) = K(Y) \sqcup K(Z)$. There are $x,y \in \mc{F}$, the dual of $K(X_a)$, such that $\mc{F} \upharpoonright x$ and $\mc{F} \upharpoonright y$ are the duals of $K(Y)$ and $K(Z)$. Let $b= \sigma_a(x)$ and $c = \sigma_a(y)$. Then $B_b$ and $C$ share the same invariants $\lambda$ and $r$, and similarly for $B_c$ and $D$. $B_b$ and $B_c$ are uniform. We can apply Pierce's Corollary~1.8.2 to split $C$ and $D$ into products of a uniform algebra and a superatomic (or trivial) algebra. By Theorem~\ref{thm:stone-space-classification} the uniform parts must be isomorphic to $B_b$ and $B_c$ respectively, so $C \cong B_b + C^*$ and $D \cong B_c + D^*$. As subalgebras, $\nu(C^*),\nu(D^*) \leq \nu(B_a)\leq\omega$, but a nontrivial superatomic algebras must have $\nu$ a successor ordinal. Thus $\nu(C') < \omega$ and $\nu(D') < \omega$.
    \end{proof}

    \begin{claim}
        If $a \in M \cap \Gamma_2(\mc{Q}^2)$ and $C$ is superatomic of rank $< \omega$, then $B_a \cong B_a \oplus C$.
    \end{claim}
    \begin{proof}
        Since $\nu(B_a) = \lambda(B_a) = \omega$, $\nu(C) < \omega$, and $C$ is superatomic, by Corollary \ref{cor:2.1.4} we have $B_a + C \cong B_a$ as they share the same invariants.
    \end{proof}

\end{proof}

\subsection{Representing submonoids of \texorpdfstring{$\mc{P}^2$}{P²}}

% \begin{proposition}[Proposition 2.7.3]\label{prop:2.7.3}
%     Let $M$ be a locally countable submonoid of $\Delta^2 \Psi \Omega \mc{N}^2 \subseteq \mc{L}^{2}$ such that
%     \begin{enumerate}
%         \item $M$ has the refinement property, and
%         \item if $(a_i)_{i < n} \in \alpha \in M$, then there are $\alpha_i \in M$ such that $T \alpha_i = a_i$ for $i < n$, and $\sum_{i < n} \alpha_i = \alpha$.
%     \end{enumerate}
%     Then $M^*$ is isomorphic to a subsemigroup of \UBA. For $a \in M$, let $B_a$ be the associated algebra. Each subalgebra of $B_a$ is of the form $B_b$ for some $b \in M$, plus possibly some parts away from the perfect kernel.
% \end{proposition}
% \begin{proof}
%     We consider $\alpha \mapsto \delta(\alpha) = ((\beta_i) : \sum \beta_i = \alpha)$ as an embedding of $M$ into $\mc{K}^3 \subseteq \mc{L}^3$. For each $\alpha \in M$ we choose $\sigma_{\alpha} \in \mc{M}$ such that $\Delta^{4} \sigma_\alpha(1) = \delta(\alpha)$ and $d(\sigma_\alpha) \leq 3$. From these we construct $B_\alpha$ whose measure is equivalent to $\sigma_\alpha$. We have $B_{\alpha + \beta} \cong B_{\alpha} + B_{\beta}$.

%     Suppose that $\alpha,\beta \in M_0$ and $B_\alpha \cong B_\beta + C$ for some other algebra $C$. Since $\alpha \in M$ is stable, there is $\gamma \in M$ such that $\alpha = \beta + \gamma$. (Why? TODO.)

% \end{proof}

\begin{proposition}[Proposition 2.12.1]\label{prop:2.12.1}
    Let $N$ be a countable submonoid of $\mc{P}^2$ such that
    \begin{enumerate}
        \item $N$ has the refinement property;
        \item if $(\alpha_0,\alpha_1) \in A \in N$, then $A = A_0 + A_1$ in $N$ where $T A_0 = \alpha_0$ and $T A_1 = \alpha_1$.
    \end{enumerate}
    Then $N \cap \mathcal{Q}^2$ is isomorphic to a subsemigroup of \UBA.

    \uline{If $M^* \subseteq \mathcal{Q}^2$ and $M = M^* \cup \{0\}$ is a pure submonoid of $N$ then, taking this isomorphism to be $a \mapsto B_a$ (with $B_0$ the trivial monoid), we may moreover ensure that if $a,b \in M$ and $B_b \cong B_a \oplus D$ for some algebra $D$, then there is $t \in N$ with $a + t = b$ and $D \oplus B_s \cong B_{t + s}$ for every $s \in M^*$. If $t \in M^*$ then there is $E$ such that $B_t \cong D \oplus E$ and $B_s \oplus E \cong B_s$ for all $s \in M^*$.}
\end{proposition}
\begin{proof}
    Let $N_1 = \{ B \in \mc{N}^2 : \Pi_2 B \in N\}$. Then Pierce argues for the following facts. $N_1$ is a countable submonoid of $\mc{N}^2$ and $\Gamma_2$ embeds $N \cap \mc{Q}^2$ into $N_1^*$. $N_1$ has the refinement property and if $(a_i)_{i < n} \in \alpha \in N_1$, then there are $\alpha_i \in N_1$ such that $T \alpha_i = a_i$ for $i < n$, and $\sum_{i < n} \alpha_i = \alpha$. Thus, by Proposition \ref{prop:new}, $N_1^*$ is isomorphic to a subsemigroup of $\mathbf{UBA}$.

    Now, suppose that we have $M \subseteq \mc{Q}^2$ a pure subsemigroup of $N$. $\Gamma_2 M^*$ may not be a pure subsemigroup of $N_1 = \{ B \in \mc{N}^2 : \Pi_2 B \in N\}$, but it satisfies a related property.
    
    \begin{claim}
        If $A,B \in \Gamma_2 M^*$ and $C \in N_1$ satisfy $A = B + C$ and $\Pi_2 C \neq 0$, then there is $C' \in \Gamma_2 M^*$ such that $A = B + C'$ and $\Pi_2(C) = \Pi_2(C') \in \mc{Q}^2$.
    \end{claim}
    \begin{proof}
        Given $A = B + C$ and applying $\Pi_2$ we get $\Pi_2 A = \Pi_2 B + \Pi_2 C$ where $\Pi_2 A, \Pi_2 B \in M$ and $\Pi_2 C \in N$. Then since $M$ is pure in $N$, $\Pi_2 C \in M^* \subseteq \mc{Q}^2$. Applying $\Gamma_2$, we get
        \[ A = B + \Gamma_2 \Pi_2 C.\]
        Letting $C' = \Gamma_2 \Pi_2 C$, we have $C' \in \Gamma_2 M^*$ and $A = B + C'$.
    \end{proof}

    \begin{claim}
        If $C \in \Gamma_2\mc{Q}^2$ and $D \in \mc{N}^2$ have $\Pi_2(C) = \Pi_2(D)$, then there is $E \in \mc{N}^2$ such that $C = D + E$ and $TTE \equiv 0^*$.
    \end{claim}
    \begin{proof}
        We begin by arguing that there is $d \in \mc{N}^1$ such that $TC = TD + d$. We have $TTC = \omega^*$ and $TTD \equiv \omega^*$. Thus there is $h \in \mc{N}^0$ such that $h \equiv 0^*$ and $TTC = TTD + h$. By Proposition \ref{prop:2.10.3}, there is a unique $d \in \mc{N}^1$ such that $\Pi_1(d) = 0$ and $Td = h$. Since $\Pi_2(D) = \Pi_2(C)$, we have $\Pi_1(TD + d) = \Pi_1(TD) + \Pi_1(d) = T\Pi_2(D) = T\Pi_2(C) = \Pi_1(TC)$
        and $T(TD + d) = TTD + Td = TTD + h = TTC$. By the uniqueness clause of Proposition \ref{prop:2.10.3}, $TC = TD + d$.
        
        Now $T0 = \Pi_1(d) = 0$, so by Proposition~\ref{prop:2.11.5} we can lift $d$ to a unique $E \in \mc{N}^2$ with $\Pi_2(E) = 0$ and $TE = d$. Then $T(D + E) = TD + d = TC$ and $\Pi_2(D + E) = \Pi_2(D) + \Pi_2(E) = \Pi_2(D) = \Pi_2(C)$. The uniqueness clause of Proposition \ref{prop:2.11.5} gives $C = D + E$, and $TTE = Td = h \equiv 0^*$.
    \end{proof}

    \begin{claim}
        If $C \in \mc{N}^1$ has $TC \equiv 0^*$ then $\Pi_1 C = 0$. If $C \in \mc{N}^2$ has $TTC \equiv 0^*$ then $\Pi_2 C = 0$.
    \end{claim}
    \begin{proof}
        If $TC \equiv 0^*$, then
        \[ T \Pi_1 C = \Pi_0(TC) = 0.\] By Proposition~\ref{prop:1.13.2} this implies that $\Pi_1 C = 0$. A similar argument works for the second clause.        
    \end{proof}
    
    \begin{claim}
        If $C \in \Gamma_2 \mc{Q}^2$, $D \in \mc{N}^2$, and $TTD \equiv 0^*$, then $C + D = C$.
    \end{claim}
    \begin{proof}
        It suffices by the uniqueness clause of Proposition \ref{prop:2.11.5} to argue that $\Pi_2(C+D) = \Pi_2(C)$ and $TC + TD = TC$. The former is true as $TTD \equiv 0^*$ implies that $\Pi_2(D) = 0$. The latter will follow from the uniqueness clause of Proposition \ref{prop:2.10.3} once we argue that $\Pi_1 TC + \Pi_1 TD = \Pi_1 TC$ and $TTC + TTD = TTC$. Since $TTD \equiv 0^*$, we have $\Pi_1 TD = 0$. We have $TTC = \omega^*$ so that, regardless of $TTD$, we have $TTC + TTD = TTC$.
    \end{proof}

    We now apply Proposition \ref{prop:new}. %TODO
    Let $a \mapsto B_a$ be the associated embedding of $N_1^*$ into $\mathbf{UBA}$. Taking $B_0=\mathbf{0}$, the trivial Boolean algebra, extends it to a monoid embedding of $N_1$ into $\mathbf{UBA}\cup\{\mathbf{0}\}$. Then we get an embedding of $M$ into $\mathbf{UBA}$ by $a \mapsto B_{\Gamma_2 a}$. Suppose that $a,b \in M$ and that $B_{\Gamma_2 a} \cong B_{\Gamma_2 b} + D$ for some algebra $D$. By the extra clause of Proposition \ref{prop:new}, there is $t \in N_1$ such that $\Gamma_2 a = \Gamma_2 b + t$ and $D \cong B_t + S$ where $S$ is superatomic. Set $t' = \Pi_2(t) \in N$. Applying $\Pi_2$ to $\Gamma_2 a = \Gamma_2 b + t$ gives $a = b + t'$. If $t' \neq 0$, purity gives $t' \in M$, so $\Pi_2(\Gamma_2(t')) = t' = \Pi_2(t)$. By the claim comparing elements with the same projection, $\Gamma_2(t') = t + s$ for some $s \in \mc{N}^2$ with $TTs \equiv 0^*$. Thus $c + s = c$ for every $c \in \Gamma_2 \mc{Q}^2$. If $t' = 0$, then $a = b$ and $\Pi_0(TTt) = TT(\Pi_2(t)) = 0$. Hence $TTt \equiv 0^*$, so $c + t = c$ for every $c \in \Gamma_2 \mc{Q}^2$.
\end{proof}

\subsection{Pure submonoids}

\begin{definition}
    Let $M \subseteq N$ be m-monoids. We say that $M$ is a pure submonoid of $N$ (and $N$ is a pure extension of $M$) if whenever $a,b \in M$ and $c \in N$ satisfy $a = b + c$, $c \in M$
\end{definition}

\begin{lemma}{\ }\label{lem:pure-union}
    \begin{enumerate}
        \item  If $N$ is a pure extension of $M$ and $P$ is a pure extension of $N$, then $P$ is a pure extension of $M$.
        \item If $(M_k : k < \omega)$ is a sequence of m-monoids such that $M_{k+1}$ is a pure extension of $M_k$ for all $k < \omega$, then $\bigcup_{k < \omega} M_k$ is a pure extension of all $M_\ell$ for $\ell < \omega$.
    \end{enumerate}
\end{lemma}
\begin{proof}
    (1) Suppose that $f,g \in M$ and $h \in P$ satisfy $f = g + h$. Since $N$ is pure in $P$, $h \in N$, and since $M$ is pure in $N$, $h \in M$.

    (2) Let $M=\bigcup_{\ell<\omega} M_\ell$. Suppose that $f,g \in M_k$ and $h \in M$ satisfy $f = g + h$. Then $h \in M_\ell$ for some $\ell$ which we can choose to be $\geq k$, and since $M_k$ is pure in $M_\ell$, $h \in M_k$.
\end{proof}

\subsection{Special monoids}

\begin{definition}
    Let $M$ be an m-monoid. An element $e \in M$ is special in $M$ if for all $f \in M$, $e + f = e$ implies $f = 0$. The set of all elements that are special in $M$ will be denoted by $M_s$. We say that $M$ is special if every element of $M$ is generated by a sum of special elements, i.e., $M$ is generated by $M_s$. If $M$ is a submonoid of the m-monoid $N$, $N$ is a special extension of $M$ if every element that is special in $M$ is special in $N$, that is, $M_s \subseteq N_s$.
\end{definition}

Given an m-monoid, we define a natural preorder by setting $b \leq a$ if there is $c$ such that $b + c = a$. A special element $a$ satisfies the Schroder-Bernstein property: if $a \leq b$ and $b \leq a$ then $a = b$.

\begin{lemma}[Lemma 2.13.2]{\ }\label{lem:2.13.2}
    \begin{enumerate}
        \item  If $N$ is a special extension of $M$ and $P$ is a special extension of $N$, then $P$ is a special extension of $M$.
        \item If $(M_k : k < \omega)$ is a sequence of m-monoids such that $M_{k+1}$ is a special extension of $M_k$ for all $k < \omega$, then $\bigcup_{k < \omega} M_k$ is a special extension of all $M_\ell$ for $\ell < \omega$.
    \end{enumerate}
\end{lemma}

\begin{proposition}[Proposition 2.13.3]\label{prop:2.13.3}
    If $e$ is a non-zero element of the m-monoid $M$, then there is a special \underline{and pure} extension $N$ of $M$ such that:
    \begin{enumerate}
        \item $e = e_0 + e_1$, where $e_0$ and $e_1$ are not zero and special in $N$;
        \item $N$ is generated as a monoid by $M \cup \{e_0,e_1\}$;
        \item if $f' = f + m e_0 + n e_1$ with $f',f \in M$ non-zero and $m,n \in \omega$, then $m = n$ and $f' = f + me$;
        \item if $\Lambda : M \to M'$ is a morphism of m-monoids, and $\Lambda e = f_0 + f_1$ in $M'$, then there is an extension $\Lambda'$ of $\Lambda$ to a morphism from $N$ to $M'$ such that $\Lambda' e_0 = f_0$ and $\Lambda' e_1 = f_1$.
    \end{enumerate}
\end{proposition}
\begin{proof}
    We can see that $N$ is a pure extension of $M$ from property (3). If $f = g + h$ with $f,g \in M$, we can write $h = h' + m e_0 + n e_1$ with $h' \in M$. Then $f = (g + h') + m e_0 + n e_1$, whence by (3) we have $m = n$ and $h = h' + m e \in M$.
    
    For a more direct argument to shed some light on what is going on, the construction of $N$ is as follows. Let $P = M \times \mathbb{N} \times \mathbb{N}$ be the monoid product, with addition on $\mathbb{N}$. Define an equivalence relation $\sim$ on $P$ by $(f,m,n) \sim (f',m',n')$ if and only if $m - n = m' - n'$, $f + me = f' + m' e$, and $f + ne = f' + n' e$. Let $N = P / \sim$ be the quotient monoid. Suppose that $(f,0,0) = (f',0,0) + (g,m,n)$ in $N$. We must argue that $(g,m,n) \sim (g',0,0)$ for some $g'$. Since $(f,0,0) = (f'+g,m,n)$ we have $m = n$ and $f = f' + g + m e$. Then, letting $g' = g + me$, we have $(g,m,n) \sim (g',0,0)$.
\end{proof}

\begin{corollary}[Corollary 2.13.4]
    If $M$ is a countable m-monoid, then there is a special \underline{and pure} extension $N$ of $M$ such that $N$ is a countable, special, atomless $m$-monoid.
\end{corollary}
\begin{proof}
    Repeatedly apply Proposition \ref{prop:2.13.3}, using Lemmas \ref{lem:pure-union} and \ref{lem:2.13.2} to show that the extension is special and pure.
\end{proof}

\subsection{Refinements}

\begin{proposition}[Proposition 2.14.2]\label{prop:2.14.2}
    If $e_0$, $e_1$, $f_0$, and $f_1$ are non-zero elements of the m-monoid $M$ that satisfy $e_0 + e_1 = f_0 + f_1$, then there is a special \uline{and pure} extension $N$ of $M$ such that
    \begin{enumerate}
        \item $N$ contains special elements $\{g_{i,j} : i,j = 0,1\}$ such that $e_i = \sum_{j=0,1} g_{i,j}$ and $f_j = \sum_{i = 0,1} g_{i,j}$ for $i,j = 0,1$;
        \item $N$ is generated as a monoid by $M \cup \{g_{i,j} : i,j = 0,1 \}$;
        \item if $g' = g + \sum_{i,j = 0,1} r_{i,j} g_{i,j}$ with $g,g' \in M$ and $r_{i,j} \in \omega$ then there are $m_i,n_j \in \omega$ such that $r_{i,j} = m_i + n_j$ for $i,j = 0,1$, and $g' = g + \sum_{i=0,1} m_i e_i + \sum_{j=0,1} n_j f_j$ in $M$;
        \item if $\Lambda: M \to M'$ is a morphism of m-monoids and the $h_{i,j}$ are non-zero elements of $M'$ satisfying $\Lambda e_i = \sum_{j = 0,1} h_{i,j}$ and $\Lambda f_j = \sum_{i = 0,1} h_{i,j}$ for $i,j=0,1$, then there is an extension $\Lambda'$ of $\Lambda$ to a morphism of $N$ to $M'$ that satisfies $\Lambda'(g_{i,j}) = h_{i,j}$ for $i,j = 0,1$.
    \end{enumerate}
\end{proposition}
\begin{proof}
    We can obtain the purity from (3). Suppose that $f = g + h$ with $f,g \in M$. We can write $h = h' + \sum_{i,j = 0,1} r_{i,j} g_{i,j}$ with $h' \in M$. Then $f = (g + h') + \sum_{i,j = 0,1} r_{i,j} g_{i,j}$ and by (3) there are $m_i$ and $n_j$ such that $r_{i,j} = m_i + n_j$, and so
    \[ h = h' + \sum_{i,j = 0,1} r_{i,j} g_{i,j} = h' + m_0 e_0 + m_1 e_1 + n_0 f_0 + n_1 f_1.\]

    Again, we will also outline the direct argument. Let $M_2(\mathbb{N})$ be the $2 \times 2$ matrices with entries in $\mathbb{N}$. Matrix addition makes this a monoid. Let
\[ \alpha_0 =
\begin{bmatrix}
  1 & 1 \\
  0 & 0
\end{bmatrix}
, \alpha_1 =
\begin{bmatrix}
  0 & 0 \\
  1 & 1
\end{bmatrix}
, \beta_0 =
\begin{bmatrix}
  1 & 0 \\
  1 & 0
\end{bmatrix}
, \beta_1 =
\begin{bmatrix}
  0 & 1 \\
  0 & 1
\end{bmatrix}
.\]
Define a semigroup homomorphism $\phi : M_2(\mathbb{N}) \to \mathbb{Z}$ by
\[ \phi\left(\begin{bmatrix}
  a & b \\
  c & d
\end{bmatrix}\right) = a + d - b - c.\]
Note that $\phi(\alpha_i) = \phi(\beta_j) = 0$ for $i,j = 0,1$. We also make use of the following lemma.

\begin{lemma}[Lemma 2.14.1]{\ }
    \begin{enumerate}
        \item Every $\gamma \in M_2(\omega)$ can be represented in the form
        \begin{equation}\tag{*}\label{eq:reduced-representation} \gamma = \delta + \sum_{i = 0,1} m_i \alpha_i + \sum_{j = 0,1} n_j \beta_j, \end{equation}
        where $\delta \in M_2(\omega)$ is either diagonal or counter-diagonal, and the $m_i,n_j \in \omega$ satisfy $n_0n_1 = 0$. We call such a representation reduced.
        \item In the reduced representation \eqref{eq:reduced-representation} of $\gamma$, the matrix $\delta$ is zero if and only if $\phi(\gamma) = 0$; in this case, the reduced representation is unique.
    \end{enumerate}
\end{lemma}

Let $P$ be the monoid product $M \times M_2(\mathbb{N})$. Define a relation on $P$ by setting $(g,\gamma) \sim (g',\gamma')$ if there is $\delta \in M_2(\mathbb{N})$ and $m_i,n_j,m_i',n_j' \in \mathbb{N}$ such that
    \begin{equation}\label{eq:matrix-decompositions} \gamma = \delta + \sum_i m_i \alpha_i + \sum n_j \beta_j, \quad \gamma' = \delta + \sum_i m_i' \alpha_i + \sum n_j' \beta_j \end{equation}
    and
    \begin{equation}\label{eq:coefficient-equality} g + \sum_i m_i e_i + \sum_j n_j f_j = g' + \sum_i m_i' e_i + \sum_j n_j' f_j. \end{equation}
    Putting the equations in~\eqref{eq:matrix-decompositions} in reduced form, we can use the fact that $e_0 + e_1 = f_0 + f_1$ to modify~\eqref{eq:coefficient-equality} correspondingly. The transitive closure $\approx$ of $\sim$ is an equivalence relation. Let $N = P / \approx$. $M$ embeds in $N$ via $g \mapsto (g,0)$.

    We must show that $M$ is pure in $N$. Suppose that $(g,0) = (g',0) + (h,\gamma) = (g' + h,\gamma)$. Then there is a sequence
    \[ (g,0) = (g_0,\gamma_0) \sim (g_1,\gamma_1) \sim \cdots \sim (g_t,\gamma_t) = (g' + h,\gamma).\]
    Then argue that $\phi(\gamma) = \phi(\gamma_t) = \cdots = \phi(\gamma_0) = \phi(0) = 0$, so that the reduced forms in~\eqref{eq:matrix-decompositions} are unique. Then we can write
    \[ \gamma_t = \sum_i m_i \alpha_i + \sum_j n_j \beta_j \]
    and check that
    \[ g = g' + h + \sum m_i e_i + \sum n_j f_j.\]
    We then note that for $h' =  h + \sum m_i e_i + \sum n_j f_{j}$, which is an element of $M$, $(h,\gamma) \sim (h',0)$ and so $h' = (h,\gamma) / \approx$ was actually in $M$.
\end{proof}

Hence any m-monoid can be embedded in a refinement monoid (r-monoid for short), which is an m-monoid satisfying in addition the RP.

\subsection{Models}

\begin{definition}
    Let $\mc{R}$ be the set of countable, non-empty subsets $\alpha$ of $\mc{P}^{<\omega} - \{()\}$ satisfying CP and such that all elements of $\alpha$ have a common sum, that is, whenever $(a_i)_{i < n}$ and $(b_j)_{j < m}$ are elements of $\alpha$, $\sum_{i < n} a_i = \sum_{j < m} b_j$. We define the addition, trace, and additive identity on $\mc{R}$ as on $\mc{P}^1$.
\end{definition}

Note that $\mc{P}^1 \subseteq \mc{R}$.

\begin{definition}
    Let $M$ be a countable m-monoid. A submodel of $M$ is a mapping $\Psi : M \to \mc{R}$ such that
    \begin{enumerate}
        \item $\Psi(e) = 0$ if and only if $e = 0$,
        \item $\Psi(e) + \Psi(f) \subseteq \Psi(e + f)$ for all $e,f \in M$.
        \item for every $e\in M$ and every finite tuple $\mathbf{a} \in \mc{P}^{< \omega}$, including the empty tuple,
        \[
            ([\omega^*],\mathbf{a})\in\Psi(e)
            \quad\Longrightarrow\quad
            ([\omega^*],[\omega^*],\mathbf{a})\in\Psi(e).
        \]
    \end{enumerate}
    A submodel $\Psi$ of $M$ is a model of $M$ if it is an m-monoid morphism of $M$ to $\mc{P}^1 = \Delta \mc{P}$ such that
    \begin{enumerate}[resume]
        \item if $e \in M_s$, $f \in M$, and $e \neq f$, then $\Psi(e) \neq \Psi(f)$.
    \end{enumerate}
\end{definition}

Pierce's definition of a submodel omits condition (3), which Ketonen includes in his definition of $G'$. This omission leaves a gap in the proof of the Basic Lemma (Pierce's Proposition~2.19.1, Lemma~\ref{lem:2.19.1} here). Adding condition (3) requires minor changes to the proofs of Pierce's Proposition~2.18.1(b) and Lemma~2.19.2, both of which are used in that argument. %We briefly explain after the corresponding statements the required modifications.

Let $\hat{w}$ consist of all finite tuples of $[\omega^*]$ and $0$ with at least one $[\omega^*]$ appearing. This is modified from Pierce, where $\hat{w}$ was defined as the set of finite tuples $(0,\ldots,0,[\omega^*],0,\ldots,0)$ with only a single $[\omega^*]$ appearing. This modification is made so that $\hat{w}$ is an admissible value for a submodel to take.

For a subset $\alpha$ of $\mc{P}^{<\omega} - \{()\}$, the domain of $\alpha$ is
\[\dom \alpha = \{ a \in \mc{P} : \text{ $a$ occurs in some $\mathbf{a} \in \alpha$}\}.\]
If $M$ is a collection of subsets of $\mc{P}^{<\omega} - \{()\}$, usually when $M$ is a submonoid of $\mc{R}$, let $\dom M = \bigcup_{\alpha \in M} \dom \alpha$.

\begin{definition}
    Let $M$ and $N$ be m-monoids with $M$ a submonoid of $N$. Let $\Psi$ be a submodel of $M$ and let $\Theta$ be a submodel of $N$. $\Theta$ is an expansion of $\Psi$ if for all $e \in M$,
    \[ \Theta(e) \cap \bigl((\dom \Psi(M))^{<\omega} - \{()\}\bigr) = \Psi(e).\]
\end{definition}

\begin{proposition}[Proposition 2.16.3]\label{prop:2.16.3}
Let \(M_0 \subseteq M_1 \subseteq \cdots\) be an increasing sequence
of \(m\)-monoids with union \(M\). For each \(k<\omega\), let
\(\Psi_k\) be a submodel of \(M_k\), and suppose that
\(\Psi_{k+1}\) is an expansion of \(\Psi_k\). For \(e\in M_k\), put
\[
    \Theta_k(e)=\bigcup_{n\geq k}\Psi_n(e).
\]
Then the following hold for every \(k<\omega\).
\begin{enumerate}
    \item \(\Theta_k\) is a submodel of \(M_k\) expanding \(\Psi_k\).
    \item If \(k\leq n\), then
          \(\Theta_n\upharpoonright M_k=\Theta_k\).
    \item If \(\Psi_n\) is a model for every \(n\geq k\), then
          \(\Theta_k\) is a model of \(M_k\).
\end{enumerate}
Thus there is a well-defined map \(\Theta_\omega:M\to\mc{R}\)
given by \(\Theta_\omega(e)=\Theta_k(e)\) whenever \(e\in M_k\).
It is a submodel of \(M\) expanding every \(\Psi_k\).
If every \(\Psi_k\) is a model, then \(\Theta_\omega\) is a model
of \(M\). We call \(\Theta_\omega\) the limit of the sequence.
\end{proposition}

The following lemma is what Ketonen calls the Basic Lemma.

\begin{lemma}[Proposition 2.19.1]\label{lem:2.19.1}
    If $M$ is a countable, special m-monoid, and $\Psi$ is a submodel of $M$, then there is an expansion of $\Psi$ to a model of $M$.
\end{lemma}

\subsection{Chains of models and special extensions}

\begin{proposition}[Proposition 2.17.1]\label{prop:2.17.1}
    Let $M_0 \subseteq M_1 \subseteq \cdots$ be a chain of countable submonoids of the m-monoid $M$ and suppose that for $k < \omega$, $\Psi_k$ is a model of $M_k$ with $\Psi_{k+1}$ an expansion of $\Psi_k$. Assume that:
    \begin{enumerate}[label=(\roman*),ref=\roman*]
        \item each $M_k$ is special, and $M_{k+1}$ is a special \underline{and pure} extension of $M_k$;
        \item\label{cond:2.17.1-matrix} if $e_0 + e_1 = f_0 + f_1$ in $M_k$, then there are $g_{i,j} \in M_{k+1}$ such that $e_i = \sum_{j=0,1} g_{i,j}$ and $f_j = \sum_{i=0,1} g_{i,j}$ for $i,j = 0,1$;
        \item\label{cond:2.17.1-split} if $e \in M_k$ and $(a_0,a_1) \in \Psi_k(e)$, then $e = e_0 + e_1$ in $M_{k+1}$ where $T \Psi_{k+1}(e_i) = a_i$ for $i = 0,1$.
    \end{enumerate}
    If $\Psi_0 M_0^* \subseteq \mathcal{Q}^1$, then $a \mapsto B_a$ embeds $M_0^*$ into $\mathbf{UBA}$. Extend the family to $M_0$ by taking $B_0$ to be the trivial Boolean algebra. For $a,b \in M_0$ the following hold.
    \begin{enumerate}
        \item $B_0 \cong \mathbf{0}$ and $B_a \oplus B_b \cong B_{a+b}$.
        \item if $B_a \cong B_b$, then $a = b$
    \end{enumerate}
    Moreover, if $P$ is pure in $M_0$, 
    \begin{enumerate}
        \item \uline{for $a,b \in P$, if $B_b \cong B_a \oplus D$ for some algebra $D$, then there is $t \in P$ with $a + t = b$ and $D \oplus B_s \cong B_{t + s}$ for every $s \neq 0$.}
    \end{enumerate}
\end{proposition}
\begin{proof}
    We may assume that $M = \bigcup_{k < \omega} M_k$. Let $\Theta$ be the limit of the sequence $\Psi_k$ which is a model of $M$ and an expansion of each $\Psi_k$ by Proposition \ref{prop:2.16.3} (2.16.3). For each $e \in M$, define
    \[ \Lambda(e) = \{ (\Theta f_i)_{i < n} : (f_i)_{i<n} \in M^{<\omega} - \{()\},\ \sum_{i < n} f_i = e \}.\]
    Let $N = \{ \Lambda(e) : e \in M \}$. Pierce shows that $\Lambda$ embeds $M$ as a submonoid of $\mc{P}^2$ and that $\Lambda(M_0^*) \subseteq \mc{Q}^2$. Indeed, for $e \in M_0^*$, $TT\Lambda(e)=T\Theta(e)=T\Psi_0(e)=[\omega^*]$. Proposition~\ref{prop:2.12.1} therefore gives the asserted embedding of $M_0^*$.

    For the moreover clause, suppose that $P$ is pure in $M_0$, and argue as follows. Let $Q=\Lambda(P)$. Then $Q^*=\Lambda(P^*) \subseteq \Lambda(M_0^*) \subseteq \mc{Q}^2$. We will argue that $Q$ is a pure submonoid of $N$. Suppose that $\Lambda(e) = \Lambda(f) + \Lambda(g)$ where $e,f \in P$ and $g \in M$. Write $f = \sum_{i < n} f_i$ and $g = \sum g_i$ as a sum of special elements. Then $(\Theta f_0,\ldots,\Theta f_{n-1},\Theta g_0,\ldots,\Theta g_{m-1}) \in \Lambda(e)$, say as witnessed by $e = \sum_{i < n} f_i' + \sum_{i<m} g_i'$ with $\Theta f_i' = \Theta f_i$ for $i < n$ and $\Theta g_i' = \Theta g_i$ for $i < m$. Since the $f_i$ and $g_i$ are special, $f_i = f_i'$ and $g_i = g_i'$. But then $e = f + g$, and since $P$ is pure in $M_0$, $g \in P$. Thus $\Lambda(g) \in Q$.

    For $a,b \in P^*$, apply the moreover clause of Proposition~\ref{prop:2.12.1} to $Q^*$, whose union with $\{0\}$ is $Q$. The remainder in $N$ belongs to $Q$ by purity, so it is $\Lambda(t)$ for some $t \in P$. Pulling back along $\Lambda$ gives $a+t=b$ and $D \oplus B_s \cong B_{t+s}$ for every $s \in M_0^*$. If $a=0$, then $D \cong B_b$ and we may take $t=b$. If $b=0$, the decomposition forces $a=0$ as well.
\end{proof}

\begin{proposition}[Proposition 2.18.1]\label{prop:2.18.1}
    Let $M$ be a countable m-monoid, and suppose that $\Theta$ is a submodel of $M$.
    \begin{enumerate}
        \item Suppose $e \in M^*$ and $(a,\mathbf{b}) \in \Theta(e)$, where $\mathbf{b}=(b_1,\ldots,b_{n-1})$ is a nonempty tuple. If $a \neq 0$ and $T\mathbf{b}=\sum_{j=1}^{n-1} b_j \neq 0$, then there is a special \uline{and pure} extension $N$ of $M$ and an expansion $\Theta'$ of $\Theta$ to a submodel of $N$ with the properties:
        \begin{enumerate}
            \item $N$ is generated by $M \cup \{e_0,e_1\}$ where $e_0,e_1$ are non-zero special in $N$ and $e = e_0 + e_1$;
            \item $(a) \in \Theta'(e_0)$ and $\mathbf{b} \in \Theta'(e_1)$;
            \item $\Theta' \upharpoonright M = \Theta$.
        \end{enumerate}
        \item If $e_0 + e_1 = f_0 + f_1$ in $M^*$, then there is a special \uline{and pure} extension $N$ of $M$ that is generated by $M \cup \{g_{i,j} : i,j = 0,1\}$ with the $g_{i,j}$ non-zero special elements of $N$ and $e_i = \sum_{j = 0,1} g_{i,j}$ and $f_j = \sum_{i=0,1} g_{i,j}$ for $i,j = 0,1$, and there is an expansion $\Theta'$ of $\Theta$ to a submodel of $N$.
    \end{enumerate}
\end{proposition}
\begin{proof}
    The monoid $N$ for (1) is chosen using Proposition \ref{prop:2.13.3} (2.13.3) and for (2) using Proposition \ref{prop:2.14.2} (2.14.2). Thus, we can choose $N$ in both cases to be a pure extension. The rest of the argument is the extension of $\Theta$ to $\Theta'$, which is the same.
\end{proof}

\subsection{Putting it all together}

We now prove Theorem \ref{thm:rigid-ketonen}. Let $P$ be a countable commutative conical monoid which we will embed in $BA$. Starting with a countable m-monoid $M_0$ containing $P$ as a subsemigroup of $M_0^*$, we will construct a chain of countable m-monoids $M_k$ and models $\Psi_k$ of $M_k$ satisfying Proposition \ref{prop:2.17.1}. The construction of the $M_k$ is inductive, with the inductive step being given by the following lemma which follows from Proposition \ref{prop:2.18.1} and the Basic Lemma, Lemma \ref{lem:2.19.1}. 

\begin{lemma}[Lemma 2.20.1]\label{lem:2.20.1}
    Let $M$ be a countable special $m$-monoid, and let $\Psi$ be a model of $M$.
    \begin{enumerate}[label=(\alph*)]
        \item If $e \in M$ and $(a_0,a_1) \in \Psi(e)$, then there exist
        a special \uline{and pure} extension of $M$ to a countable special $m$-monoid $N$,
        an expansion $\Theta$ of $\Psi$ to a model of $N$,
        and elements $e_0,e_1 \in N$ such that
        \[
            e=e_0+e_1 \qquad\text{and}\qquad T\Theta(e_i)=a_i \quad (i=0,1).
        \]
        If $a_i=0$ for some $i$, take $N=M$, $\Theta=\Psi$, $e_i=0$, and $e_{1-i}=e$, since $T\Psi(e)=a_0+a_1=a_{1-i}$.
        \item If $e_0+e_1=f_0+f_1$ in $M$, then there exist
        a special \uline{and pure} extension of $M$ to a countable special $m$-monoid $N$,
        an expansion $\Theta$ of $\Psi$ to a model of $N$,
        and elements $g_{i,j} \in N$ for $i,j=0,1$ such that
        \[
            e_i=g_{i,0}+g_{i,1} \quad (i=0,1), \qquad
            f_j=g_{0,j}+g_{1,j} \quad (j=0,1).
        \]
    \end{enumerate}
\end{lemma}

$P$ can be embedded as a pure submonoid into a countable special m-monoid $N$. We define a submodel $\Psi$ of $N$ by setting $\Psi(0) = 0$ and $\Psi(e) = \hat{w}$ for all $e \in N^*$. Lemma \ref{lem:2.19.1} expands $\Psi$ to a model $\Psi_0$ of $N$. Since $[\omega^*] = T \Psi(e) = T \Psi_0(e)$ for all $e \in N^*$, we have $\Psi_0 P \subseteq \Psi_0 N^* \subseteq \mc{Q}^1$. Set $M_0 = N$ for our first step of the inductive construction.

Now suppose that for some $m \geq 0$ we have constructed countable special m-monoids $M_0,\ldots,M_m$ with models $\Psi_0,\ldots,\Psi_m$, such that $M_{k+1}$ is a special and pure extension of $M_k$, $\Psi_{k+1}$ is an expansion of $\Psi_k$, and the condition (\ref{cond:2.17.1-matrix}) and (\ref{cond:2.17.1-split}) of Proposition \ref{prop:2.17.1} are fulfilled. We must construct $M_{m+1}$ and $\Psi_{m+1}$. Let $\{ (e_k,a_{k0},a_{k1}) : k < \omega \}$ enumerate the triples $(e,a_0,a_1)$ such that $e \in M_m$ and $(a_0,a_1) \in \Psi_m(e)$, and let $\{(e_{k0},e_{k1},f_{k0},f_{k1}) : k < \omega\}$ enumerate the quadruples $(e_0,e_1,f_0,f_1)$ such that $e_0 + e_1 = f_0 + f_1$. We will construct $M_{m+1}$ by  constructing a sequence $M_m = N_0,N_1,N_2,\ldots$ of countable special m-monoids and a sequence $\Psi_m = \Theta_0,\Theta_1,\ldots$ of models such that $N_{\ell + 1}$ is a special and pure extension of $N_\ell$, $\Theta_{\ell+1}$ is an expansion of $\Theta_\ell$ to a model of $N_{\ell+1}$, and
\begin{enumerate}
    \item if $\ell = 2k$, then $e_k = f_0 + f_1$ in $N_{\ell + 1}$ where $T \Theta_{\ell + 1}(f_i) = a_{ki}$ for $i = 0,1$, and
    \item if $\ell = 2k+1$ then $e_{ki} = \sum_{j=0,1} g_{i,j}$ and $f_{kj} = \sum_{i=0,1} g_{i,j}$ in $N_{\ell+1}$.
\end{enumerate}
These are produced by Lemma \ref{lem:2.20.1}. Then let $M_{m+1} = \bigcup N_\ell$ and $\Psi_{m+1}$ be the limit of the sequence of expansions $\Theta_\ell$. By Lemmas \ref{lem:2.13.2} and \ref{lem:pure-union}, $M_{m+1}$ is a special and pure extension of $M_m$, and by Proposition \ref{prop:2.16.3} $\Psi_{m+1}$ is an expansion of $\Psi_m$ to a model of $M_{m+1}$. We also ensured that conditions (\ref{cond:2.17.1-matrix}) and (\ref{cond:2.17.1-split}) of Proposition \ref{prop:2.17.1} are satisfied for $k = m$.

This finishes the inductive construction. Applying Proposition \ref{prop:2.17.1}, we get that $N^* = M_0^*$ embeds in $\mathbf{UBA}$. Adjoining $B_0=\mathbf{0}$ extends the family to $M_0$, with the following properties.
    \begin{enumerate}
        \item $B_0$ is trivial and $B_a \oplus B_b \cong B_{a+b}$.
        \item if $B_a \cong B_b$, then $a = b$.
        \item \uline{for $a,b \in M_0^*$, if $B_b \cong B_a \oplus D$ for some algebra $D$, then there is $t \in M_0$ with $a + t = b$ and $D \oplus B_s \cong B_{t + s}$ for every $s \in M_0^*$.}
    \end{enumerate}
Since $P \cup \{0\}$ is a pure submonoid of $M_0$, we may restrict the extended family to $P \cup \{0\}$.
    \begin{enumerate}
        \item $B_0$ is trivial and $B_a \oplus B_b \cong B_{a+b}$.
        \item if $B_a \cong B_b$, then $a = b$.
        \item \uline{if $a,b \in P$ and $B_b \cong B_a \oplus D$ for some algebra $D$, then there is $t \in P \cup \{0\}$ with $a + t = b$ and $D \oplus B_s \cong B_{t + s}$ for every $s \in P$.}
    \end{enumerate}

\section{The monoid of finite embeddings}\label{sec:monoid}

For $n \in \omega$, let $[n] = \{0,\ldots,n-1\}$. Consider the triples $(G,H,f)$ where $G$ is a graph on $[m]$, $H$ is a graph on $[n]$, $m < n$, and $f: [m] \to [n]$ is an embedding of $G$ into $H$ (as induced subgraphs). We say that the type of $(G,H,f)$ is the half-open interval $[m,n)$. For each $n$, also introduce an error symbol $E_n$.

Let $M$ be the countable monoid generated by the triples $(G,H,f)$ together with the errors $E_n$, according to the following relations:
\begin{itemize}
    \item If $(G,H,f)$ has type $\{\ell \mapsto m\}$ and $(G',H',f')$ has type $[m,n)]$ and $H \cong G'$, then $(G,H,f) + (G',H',f') = (G,H',f' \circ g)$.
    \item If $(G,H,f)$ has type $[m,n)$ and $(G',H',f')$ has type $[p,q)]$ and $[m,n) \cap [p,q) \neq \varnothing$, then $(G,H,f) + (G',H',f') = E_{(n-m) + (p-q)}$.
    \item If $(G,H,f)$ has type $[\ell,m)$ and $(G',H',f')$ has type $[m \mapsto n)$ and $H \ncong G'$, then $(G,H,f) + (G',H',f') = E_{n - \ell}$.
    \item If $(G,H,f)$ has type $[m,n)$ then $E_r + (G,H,f) = E_{r+s}$
    \item $E_r + E_s = E_{r+s}$.
\end{itemize}
Each non-zero element of $M$ is either one of the error terms $E_n$ or can be represented either in the form
\[ (G_1,H_1,f_1) + \cdots + (G_n,H_n,f_n) \]
where $(G_i,H_i,f_i)$ has type $[a_i,b_i)$ and the intervals $b_1 < a_2 < b_2 < \cdots < a_n$.

% Indeed, define the sum of
% \[ (G_1,H_1,f_1) + \cdots + (G_n,H_n,f_n) \text{ and } (G_1^*,H_1^*,f_1^*) + \cdots + (G_m^*,H_m^*,f_m^*) \]
% by...

\section{The Borel reduction}

Apply Theorem \ref{thm:rigid-ketonen} to the semigroup $M$ to get for each $a \in M$ a countable Boolean algebra $B_a$ such that
    \begin{enumerate}
        \item $B_0$ is trivial and $B_a \oplus B_b \cong B_{a+b}$.
        \item If $B_a \cong B_b$, then $a = b$.
        \item If $B_b \cong B_a \oplus D$ for some algebra $D$, then there is a $t \in M$ and a Boolean algebra $D$ such that $a + t = b$, $B_t \cong D \oplus E$, and $B_s \oplus E \cong \B_s$ for all $s \in M$. In particular, $D \oplus B_s \cong B_{s+t}$ for every $s \in M$.
    \end{enumerate}
Since there are countably many such Boolean algebras, we may use them in defining a Borel map.

\begin{definition}
    Let $G$ be a graph on domain $\mathbb{N}$. For each $n$, let $G_n$ be $G$ restricted to $[n]$, and let $f_n : G_n \to G_{n+1}$ be the embedding by containment. Define
    \[ \mc{B}(G) = \sum^*_{n \in \omega} B_{[f_n]}\]
    where this denotes the 1-point sum. The map $G \mapsto \mc{B}(G)$ is a Borel map.
\end{definition}

The next two lemmas show that this is a Borel reduction of graphs to Boolean algebras.

\begin{lemma}
    If $G \cong H$, then $\mc{B}(G) \cong \mc{B}(H)$.
\end{lemma}
\begin{proof}
    Let $\pi : G \to H$ be an isomorphism. Define a sequence of numbers $0 \leq m_0 \leq n_0 \leq m_1 \leq n_1 \leq \cdots$ such that $\pi([0,m_k]) \subseteq [0,n_k]$ and $\pi^{-1}([0,n_k]) \subseteq [0,m_{k+1}]$.
    \[ picture \]
    Define embeddings $\alpha_k : G_{m_k} \to H_{n_k}$ given by $\pi$ and $\beta_k : H_{n_k} \to G_{m_{k+1}}$ given by $\pi^{-1}$. Note that $\beta_k \circ \alpha_k$ is the inclusion map $f_{m_{k+1}-1} \circ \cdots \circ f_{m_k} : G_{m_k} \to G_{m_{k+1}}$ and $\alpha_{k+1} \circ \beta_k$ is the inclusion map $h_{n_{k+1}-1} \circ \cdots \circ h_{n_k} : H_{n_k} \to H_{n_{k+1}}$.

    Thus
    \[ \mc{B}(G) \cong B_{[f_{m_0-1} \circ \cdots \circ f_0]} + B_{[\alpha_0]} + B_{[\beta_0]} + B_{[\alpha_1]} + B_{[\beta_1]} + \cdots  \]
    and
    \[ \mc{B}(H) \cong B_{[h_{n_0-1} \circ \cdots \circ h_0]} + B_{[\beta_0]} + B_{[\alpha_1]} + B_{[\beta_1]} + \cdots \]
    But $\alpha_0 \circ f_{m_0-1} \circ \cdots \circ f_0$ is the embedding of the empty graph into $H_{n_0}$, which is the same as $h_{n_0-1} \circ \cdots \circ h_0$.
\end{proof}

\begin{lemma}
    If $\mc{B}(G) \cong \mc{B}(H)$ then $G \cong H$.
\end{lemma}
\begin{proof}
    Suppose that $\mc{B}(G) \cong \mc{B}(H)$ via an isomorphism $\gamma : \mc{B}(G) \to \mc{B}(H)$. We define an isomorphism $\pi : G \to H$ using a back-and-forth argument. In doing so, we construct a finite sequence of numbers $0 \leq m_0 \leq n_0 \leq m_1 \leq n_1 \leq \cdots$.

    Begin by picking $m_0$ arbitrarily. Consider the initial summand
    \[ B_{[f_0]} + \cdots + B_{f_{m_0}-1} \cong B_{[f_{m_0-1} \circ \cdots \circ f_0]}.\]
    It maps, via $\gamma$, to some algebra $C_0$ in $\mc{B}(H)$. There is some $n_0$ and $D_0$ such that
    \[C_0 \oplus D_0 \cong B_{[h_{n_0-1} \circ \cdots \circ h_0]} \cong B_{[h_0]} + \cdots + B_{[h_{n_0-1}]}.\]
    Thus there is $t \in M$ such that $D_0 \oplus E \cong B_t$ and $E$ is absorbed by every $B_s$ and
    \[ [f_{m_0-1} \circ \cdots \circ f_0] + t = [h_{n_0-1} \circ \cdots \circ h_0].\]
    This can only be the case if $t = [g]$ for some embedding $\alpha_0 : G_{m_0} \to H_{n_0}$.

    Now $\gamma^{-1}$ maps the initial summand
    \[ B_{[h_{n_0-1} \circ \cdots \circ h_0]} \cong B_{[h_0]} + \cdots + B_{[h_{n_0-1}]}\]
    to some algebra $C_0'$ in $\mc{B}(G)$. There is some $m_1$ and $D_0'$ such that
    \[ C_0' \oplus D_0' \cong B_{[f_1]} + \cdots + B_{f_{m_1}-1} \cong B_{[f_{m_1-1} \circ \cdots \circ f_1]}.\]
    We have 
    \[ C_0' \supseteq B_{[f_0]} + \cdots + B_{f_{m_0}-1} \cong B_{[f_{m_0-1} \circ \cdots \circ f_0]}.\]
    There is $t \in M$ such that $D_0' \equiv B_t \oplus E$ and
    \[ [h_{n_0-1} \circ \cdots \circ h_0] + t =  [f_{m_1-1} \circ \cdots \circ f_1].\]
    Then $t = [g]$ for some embedding $\beta_0 : H_{n_0} \to G_{m_1}$. Continue in this way.
\end{proof}

\begin{lemma}
    The closure under isomorphism of the image of $\mc{B}$ is Borel.
\end{lemma}
\begin{proof}
    We say that a prefix embedding $f$ into a finite graph $G$ on $[n]$ is the map from the empty set into $G$ with type $[0,n)$. Given a Boolean algebra $B$, define
    \[ I_B = \{ x \in B : x \leq y \text{ and } B \upharpoonright x \cong B_{f} \text{ where $f$ is a prefix embedding into some finite graph $G$}\}.\]
    Then we will argue that the saturation of the range of $\mc{B}$ is the class $\mc{C}$ consisting of algebras $B$ such that
    \begin{enumerate}
        \item $I_B$ is a proper maximal non-principal ideal, and
        \item for each $x \in I_B$ with $x \cong B_{g}$ where $g$ is the prefix embedding into some finite graph $G$, and each $y \in I_B$, there is $z \in I_B$ with $z \geq x \vee y$ such that $z \cong B_h$ where $h \succeq g$ is the prefix embedding into some finite graph $H \succ G$.
    \end{enumerate}

    \begin{claim}
        $\mc{C}$ is Borel and closed under isomorphism.
    \end{claim}
    \begin{proof}
        We can write down the definition of $\mc{C}$ in infinitary logic. We use the Scott sentences of $B_[g]$. To express that $I_B$ is a proper maximal ideal, it suffices to check that for any splitting $1 = x_0 \dotplus \cdots \dotplus x_{n-1}$, exactly one of the $x_i$ is not in $I_B$.
    \end{proof}

    \begin{claim}
        If $B \in \mc{C}$, then $B \cong \mc{B}(G)$ for some graph $G$.
    \end{claim}
    \begin{proof}
        Suppose that $B \in \mc{C}$. Finding a splitting $B = x_0 \dotplus y_0$, we can find some $x_0' \geq x_0$ such that $B \upharpoonright x_0' \cong B_{f_0}$. We cannot have $x_0' = 1$, so $B = x_0' \oplus y_0'$ for some $y_0' \leq y_0$. Let $G_0 = \ran(f_0)$. Since $I_B$ is non-principal, $y_0'$ is not an atom, and we can find $y' = x_1 \dotplus y_1$. Then $x_1 \in I_B$ so there is some $x_1' \geq x_1$ with $B \upharpoonright x_1' \cong B_{f_1}$. Since $B_{f_0}$ is a subalgebra of $B_{f_1}$, we must have $f_1 = g_0 \circ f_0$ for some $g$. Let $G_1 = \ran(f_1)$, so that $g_0 : G_0 \to G_1$. Continuing in this way, we construct $G$, and $B \cong \mc{B}(G)$.
    \end{proof}

    \begin{claim}
        For each graph $G$, $\mc{B}(G) \in \mc{C}$.
    \end{claim}
    \begin{proof}
        Let $B = \mc{B}(G)$. First, we must show that $I_B$ is a proper maximal non-principal idea. Given any $x \in I_B$, if the clopen set corresponding to $x$ does not contain the limit point of the 1-point sum, then it follows easily from the definition of $\mc{B}(G)$ that $x \in I_B$. So it suffices to show that if the clopen set corresponding to $x$ does contain the limit point, then $x \notin I_B$. Let $y \geq x$ be such that $B \upharpoonright y \cong B_f$. Then, for some sufficiently large $k$, $\sum_{i \geq k} B_{[f_i]}$ is a subalgebra of $B_{[f]}$. But this cannot happen, as for large enough $i$, the type of $f_i$ is incompatible with that of $[f]$. Thus $I_B$ is a proper maximal non-principal ideal.

        Now suppose that $x\ in I_B$, and $x \cong B_g$ where $g$ is the prefix embedding into a finite graph $H$. Given $y$, for some $k$, $B \upharpoonright {x + y}$ is a subalgebra of $B \upharpoonright z = \sum_{i = 0}^k B_{[f_i]} = B_{[f]}$ where $f$ is the prefix embedding into the first $k$ elements of $G$. Then $f = f_i \circ g$ for some $g$, and so $G$ is an induced subgraph of $H$.
    \end{proof}
\end{proof}

\subsubsection*{Declaration of AI Use}

This argument is a result of work over a period of about a year. The starting point was two older unpublished notes \cite{montalban-simon2017,gonzalez-montalban2023} by Montalb\'an and Simon and the strategy outline by the authors in \cite{gh-gaps} for approaching Vaught's conjecture for Boolean algebras via Scott spectral gaps and faithful Borel reducibility. We were able to sketch an argument that Scott spectral gaps for Boolean algebras are unbounded; if Boolean algebras had bounded Scott spectral gaps, then they could not be faithfully Borel complete, so this opened the door to faithful Borel completeness. This sketch was based on the construction from \cite{montalban-simon2017} together with the idea (Theorem \ref{thm:rigid-ketonen}) of proving a stronger version of Ketonen's theorem restricting how one algebra can appear as a subalgebra of another. Up to this point, ChatGPT was used to interactively understand the literature; when asked about this problem, it failed to meaningfully help. For the faithful Borel completeness, a number of ideas were generated by humans as well as in conversation with ChatGPT about Vaught's conjecture for Boolean algebras. ChatGPT generated, with these ideas and instructions as to how the proof should go, the final monoid of Section \ref{sec:monoid}. Given our understanding of the problem that we had developed we think it would not have taken too much longer of serious work to come up with it. Other than this idea, the argument in this manuscript was developed by the authors.

\bibliography{References}

@incollection{steel1978,
  author    = {Steel, John R.},
  title     = {On {Vaught}'s conjecture},
  booktitle = {Cabal Seminar 76--77},
  editor    = {Kechris, Alexander S. and Moschovakis, Yiannis N.},
  series    = {Lecture Notes in Mathematics},
  volume    = {689},
  pages     = {193--208},
  publisher = {Springer-Verlag},
  year      = {1978},
  doi       = {10.1007/BFb0069301}
}

@article{gonzalez-montalban2023,
  author  = {Gonzalez, David and Montalb{\'a}n, Antonio},
  title   = {The {$\omega$}-{Vaught}'s conjecture},
  journal = {Transactions of the American Mathematical Society},
  volume  = {376},
  number  = {8},
  pages   = {5989--6008},
  year    = {2023},
  doi     = {10.1090/tran/8950}
}

@unpublished{montalban-simon2017,
  author = {Montalb{\'a}n, Antonio and Simon, Pierre},
  title  = {Countable {Boolean} algebras},
  note   = {Unpublished notes. Results reported in
            \cite{gonzalez-montalban2023}},
  year   = {2017}
}

@article{ketonen1978,
  author  = {Ketonen, Jussi},
  title   = {The structure of countable {Boolean} algebras},
  journal = {Annals of Mathematics},
  volume  = {108},
  number  = {1},
  pages   = {41--89},
  year    = {1978},
  doi     = {10.2307/1970929}
}

@article{camerlo-gao2001,
  author  = {Camerlo, Riccardo and Gao, Su},
  title   = {The completeness of the isomorphism relation for
             countable {Boolean} algebras},
  journal = {Transactions of the American Mathematical Society},
  volume  = {353},
  number  = {2},
  pages   = {491--518},
  year    = {2001},
  doi     = {10.1090/S0002-9947-00-02659-3}
}

@article{gao2001,
  author  = {Gao, Su},
  title   = {Some dichotomy theorems for isomorphism relations
             of countable models},
  journal = {The Journal of Symbolic Logic},
  volume  = {66},
  number  = {2},
  pages   = {902--922},
  year    = {2001},
  doi     = {10.2307/2695052}
}

@article{ht-spectra,
  author  = {Harrison-Trainor, Matthew},
  title   = {{Scott} ranks of models of a theory},
  journal = {Advances in Mathematics},
  volume  = {330},
  pages   = {109--147},
  year    = {2018},
  doi     = {10.1016/j.aim.2018.03.012}
}

@misc{gh-gaps,
  author        = {Gonzalez, David and Harrison-Trainor, Matthew},
  title         = {{Scott} spectral gaps are bounded for linear orderings},
  year          = {2025},
  howpublished  = {Preprint, \url{https://arxiv.org/abs/2411.12084v2}},
  eprint        = {2411.12084},
  archivePrefix = {arXiv},
  primaryClass  = {math.LO}
}

@misc{hk-trees,
  author        = {Harrison-Trainor, Matthew and Kim, J. Thomas},
  title         = {{Scott} spectral gaps for trees are bounded},
  year          = {2026},
  howpublished  = {Preprint, \url{https://arxiv.org/abs/2602.07166v4}},
  eprint        = {2602.07166},
  archivePrefix = {arXiv},
  primaryClass  = {math.LO}
}

@misc{afk2026,
  author        = {Ackerman, Nathanael L. and Freer, Cameron E.
                   and Knight, Robin W.},
  title         = {A counterexample to {Vaught}'s conjecture
                   for {$L_{\omega_1,\omega}$}},
  year          = {2026},
  howpublished  = {Preprint, \url{https://arxiv.org/abs/2610.15217}},
  eprint        = {2610.15217},
  archivePrefix = {arXiv},
  primaryClass  = {math.LO}
}

@article{friedman-stanley1989,
  author  = {Friedman, Harvey and Stanley, Lee},
  title   = {A {Borel} reducibility theory for classes of countable structures},
  journal = {The Journal of Symbolic Logic},
  volume  = {54},
  number  = {3},
  pages   = {894--914},
  year    = {1989},
  doi     = {10.2307/2274750}
}

@article{buechler2008,
  author = {Buechler, Steven},
  title = {{Vaught}'s conjecture for superstable theories of finite rank},
  journal = {Annals of Pure and Applied Logic},
  volume = {155},
  number = {3},
  pages = {135--172},
  year = {2008},
  doi = {10.1016/j.apal.2008.03.004}
}

@article{iverson1991,
  author = {Iverson, Paul},
  title = {The number of countable isomorphism types of complete extensions of the theory of {Boolean} algebras},
  journal = {Colloquium Mathematicum},
  volume = {62},
  number = {2},
  pages = {181--187},
  year = {1991},
  doi = {10.4064/cm-62-2-181-187}
}

@article{lu-borel,
  author = {Laskowski, Michael C. and Ulrich, Danielle S.},
  title = {{Borel} complexity of modules},
  journal = {Annals of Pure and Applied Logic},
  volume = {177},
  number = {9},
  pages = {103780},
  year = {2026},
  doi = {10.1016/j.apal.2026.103780}
}

@article{graphs-fields,
  author = {Miller, Russell and Poonen, Bjorn and Schoutens, Hans and Shlapentokh, Alexandra},
  title = {A computable functor from graphs to fields},
  journal = {The Journal of Symbolic Logic},
  volume = {83},
  number = {1},
  pages = {326--348},
  year = {2018},
  doi = {10.1017/jsl.2017.50}
}

@article{morley1970,
  author = {Morley, Michael},
  title = {The number of countable models},
  journal = {The Journal of Symbolic Logic},
  volume = {35},
  number = {1},
  pages = {14--18},
  year = {1970},
  doi = {10.2307/2271150}
}

@article{ps-borel,
  author = {Paolini, Gianluca and Shelah, Saharon},
  title = {Torsion-free abelian groups are {Borel} complete},
  journal = {Annals of Mathematics},
  volume = {199},
  number = {3},
  pages = {1177--1224},
  year = {2024},
  doi = {10.4007/annals.2024.199.3.4}
}

@article{ps-faithful,
  author = {Paolini, Gianluca and Shelah, Saharon},
  title = {Torsion-free abelian groups are faithfully {Borel} complete and pure embeddability is a complete analytic quasi-order},
  journal = {Science China Mathematics},
  volume = {68},
  number = {12},
  pages = {2809--2814},
  year = {2025},
  doi = {10.1007/s11425-024-2401-0}
}

@incollection{pierce1989,
  author = {Pierce, Richard S.},
  title = {Countable {Boolean} algebras},
  booktitle = {Handbook of {Boolean} Algebras},
  editor = {Monk, J. Donald},
  chapter = {21},
  volume = {3},
  pages = {775--876},
  publisher = {North-Holland},
  address = {Amsterdam},
  year = {1989},
  url = {https://euclid.colorado.edu/~monkd/monk49.pdf}
}

@article{rubin1974,
  author = {Rubin, Matatyahu},
  title = {Theories of linear order},
  journal = {Israel Journal of Mathematics},
  volume = {17},
  number = {4},
  pages = {392--443},
  year = {1974},
  doi = {10.1007/BF02757141}
}

@article{hms1984,
  author = {Shelah, Saharon and Harrington, Leo and Makkai, Michael},
  title = {A proof of {Vaught}'s conjecture for {$\omega$}-stable theories},
  journal = {Israel Journal of Mathematics},
  volume = {49},
  number = {1--3},
  pages = {259--280},
  year = {1984},
  doi = {10.1007/BF02760651}
}

@article{silver1980,
  author = {Silver, Jack H.},
  title = {Counting the number of equivalence classes of {Borel} and coanalytic equivalence relations},
  journal = {Annals of Mathematical Logic},
  volume = {18},
  number = {1},
  pages = {1--28},
  year = {1980},
  doi = {10.1016/0003-4843(80)90002-9}
}

@book{tarski1956,
  author = {Tarski, Alfred},
  title = {Ordinal Algebras},
  publisher = {North-Holland},
  address = {Amsterdam},
  year = {1956},
  note = {With appendices by Chen-Chung Chang and Bjarni J{\'o}nsson}
}

@article{htm-tuples,
  author = {Harrison-Trainor, Matthew and Montalb{\'a}n, Antonio},
  title = {The tree of tuples of a structure},
  journal = {The Journal of Symbolic Logic},
  volume = {87},
  number = {1},
  pages = {21--46},
  year = {2022},
  doi = {10.1017/jsl.2019.92}
}

@article{gk-tuples,
  author = {Gonzalez, David and Knight, Julia},
  title = {Computable {Scott} sentences and the {Friedman}--{Stanley} embedding},
  journal = {The Journal of Symbolic Logic},
  pages = {1--27},
  year = {2026},
  note = {First View},
  doi = {10.1017/jsl.2026.10247}
}
\bibliographystyle{alpha}

\end{document}